\documentclass[11pt,a4paper,twoside]{article}

\usepackage[english]{babel}
\usepackage{amssymb}
\usepackage{mathrsfs}
\usepackage[reqno,tbtags]{amsmath}
\usepackage{amsthm}
\usepackage{amsfonts}
\usepackage{latexsym}
\usepackage{indentfirst}
\usepackage{color}
\usepackage{graphicx}
\usepackage{float}
\usepackage[T1]{fontenc}
\usepackage{txfonts}
\usepackage{esint}
\usepackage{enumerate}
\usepackage{anysize}
\usepackage[colorlinks=true,
  linkcolor=blue,
  citecolor=red,
  urlcolor=magenta,
  backref=page,
  hyperfootnotes=false]{hyperref}

\allowdisplaybreaks

\hypersetup{
  pdftitle={Planar Sobolev Extension and Trace},
  pdfauthor={Dachun Yang, Wen Yuan and Yirui Zhao}
}

\newtheorem{theorem}{Theorem}[section]
\newtheorem{lemma}[theorem]{Lemma}
\newtheorem{proposition}[theorem]{Proposition}
\theoremstyle{definition}
\newtheorem{definition}{Definition}[section]
\newtheorem{remark}[theorem]{Remark}
\newtheorem*{remark*}{Remark}

\numberwithin{equation}{section}

\DeclareMathOperator{\diam}{diam}
\DeclareMathOperator{\dist}{dist}
\DeclareMathOperator{\supp}{supp}

\begin{document}

\title{\bfseries\Large Planar Sobolev Extension and Trace}
\author{Dachun Yang, Wen Yuan and Yirui Zhao}
\date{\textcolor{red}{\today}}
\maketitle
\begingroup
\renewcommand{\thefootnote}{}
\footnotetext{2020 \emph{Mathematics Subject Classification}.
Primary 46E35. Secondary 42B25, 05C50.
\par\emph{Key words and phrases}.
Sobolev trace, linear extension, partition of unity, weighted tree,
graph sparsification.
\par This project is partially supported by the National Natural Science
Foundation of China (Grant Nos. 12431006 and 12371093), the
Beijing Natural Science Foundation (Grant No. 1262011), and the
Fundamental Research Funds for the Central Universities
(Grant No. 2253200028).}
\endgroup

\vspace{-0.7cm}
\begin{center}
\begin{minipage}{13cm}
\small\textbf{Abstract.}\quad
For $p\in(1,2)$ and any set $E\subset\mathbb R^2$, we construct a linear extension
operator from the Sobolev trace space $\dot W^{2,p}(E)$ to $\dot W^{2,p}(\mathbb R^2)$,
with norm bounded by a constant depending only on $p$. For any nonempty finite
$E$, we characterize the trace seminorm by the $\ell^p$ norm of at most
$C\#E$ linear functionals, each of depth at most six, where $C$
is absolute.
The depth bound of six and the linear dependence of the number of
functionals on $\#E$ are both optimal. The proofs strongly depend on
linear extension from the leaves of finite trees with arbitrary positive
edge weights and on the constructions of a weighted tree and an auxiliary
forest. 
\end{minipage}
\end{center}
\vspace{0.1cm}

\tableofcontents

\section{Introduction and Main Results}

The classical Whitney extension problem concerns the extension of 
a function defined on
a subset of $\mathbb R^n$ to $C^m(\mathbb R^n)$
(see Whitney \cite{Whitney,WhitneyClosedSets,WhitneyBoundaries}).

Based on earlier work by Glaeser \cite{Glaeser}, Brudnyi and Shvartsman \cite{BrudnyiShvartsman,BrudnyiShvartsmanLinear}, 
and Bierstone,
Milman, and Paw{\l}ucki \cite{BierstoneMilmanPawlucki},
Fefferman \cite{FeffermanCriterion,FeffermanLinear} characterized $C^m$ traces on compact sets and constructed
bounded linear extension operators on arbitrary subsets of $\mathbb R^n$. For further study of the
Whitney extension problem, we refer to
\cite{FeffermanIsraelBook,CarruthFreiPearsonIsraelKlartag,CarruthFreiPearsonIsrael,FILSmoothSelection,JiangLuliONeill}.

In this article, we are interested in the corresponding extension problems
for Sobolev functions on $\mathbb R^n$ with weak derivatives of order $m$ in
$L^p(\mathbb R^n)$. Given a finite set $E\subset\mathbb R^n$ and a function
$f:E\to\mathbb R$, how small can $\|D^mF\|_{L^p(\mathbb R^n)}$ be among continuous
Sobolev functions $F$ satisfying $F|_E=f$?
The following two questions concern how to choose an extension and how
to estimate the best possible value of $\|D^mF\|_{L^p(\mathbb R^n)}$.
\begin{enumerate}
\item[\textup{(i)}] Can one choose, linearly in $f$, an extension $F$
whose Sobolev seminorm is minimal up to a multiplicative constant?
\item[\textup{(ii)}] Can one estimate the least possible seminorm of an
extension by an explicit formula in terms of the values of $f$ on $E$?
\end{enumerate}
In both questions, the constants are required to be independent of $E$.

For $m=1$ and $p\in(n,\infty)$, Shvartsman \cite{ShvartsmanFirstOrder} obtained bounded linear
extension from closed subsets of $\mathbb R^n$ using Whitney's construction
and characterized the trace seminorm.
On $\mathbb R$, bounded linear extension for any positive integer order $m$
and $p\in(1,\infty)$ was proved by Luli for finite sets (as recalled in
\cite{FIL}) and by Shvartsman \cite{ShvartsmanSobolevPoincare}
for arbitrary closed sets.
For $p\in(2,\infty)$, Israel \cite{Israel} obtained second-order linear extension
on finite planar sets $E$ and an $\ell^p$ trace formula with at most
$C(\#E)^2$ linear functionals, where $C$ depends only on $p$.

This picture of linear Sobolev extension
problems with $p\in(n,\infty)$ is completed by 
Fefferman, Israel, and Luli in \cite{FIL}. For finite $E\subset \mathbb R^n$, they also obtained
equivalence of the trace seminorm
with the $\ell^p$ norm of at most $C\#E$ linear functionals, where $C$
depends only on $m$, $n$, and $p$
(see \cite[Theorem~2]{FIL}).
In the same range of $p$, Fefferman et al.\ \cite{FILAlgorithmsI,FILAlgorithmsII,FILAlgorithmsIII} subsequently gave algorithms to
construct near-minimal Sobolev extensions and estimate the trace seminorm
on finite sets $E$ with $\#E\geq2$ in at most $C\#E\log(\#E)$ operations,
where $C$ depends only on $m$, $n$, and $p$.

However, it is still meaningful to investigate 
the larger range $mp\in(n,\infty)$ because any 
function $F\in W^{m,p}(\mathbb R^n)$
is continuous in this case and may hence be restricted to
an arbitrary subset $E\subset \mathbb R^n$, which 
was also mentioned by Fefferman et al.\ \cite[Section 1]{FIL}. In this article, we restrict our attention
to $m=n=2$, which is the case of lowest order and dimension for which
$p\in(1,n)$ and $mp\in(n,\infty)$ can hold simultaneously.
As noted by Carruth and Israel \cite[Section~1]{CIExample}, for $p=2$
this problem is well understood. Thus, we only focus on $p\in(1,2)$.
For $p\in(1,\infty)$, the \emph{homogeneous Sobolev space}
$\dot W^{2,p}(\mathbb R^2)$ and its seminorm are given by
\[
 \dot W^{2,p}(\mathbb R^2):=
 \left\{F\in W^{2,p}_{\mathrm{loc}}(\mathbb R^2):D^2F\in L^p(\mathbb R^2)\right\},
 \quad
 \|F\|_{\dot W^{2,p}(\mathbb R^2)}:=\|D^2F\|_{L^p(\mathbb R^2)},
\]
where the $L^p$ norm uses the Euclidean norm of the Hessian matrix.
For any set $E\subset\mathbb R^2$, the \emph{trace space}
$\dot W^{2,p}(E)$ consists of the restrictions to $E$ of the
continuous representatives of functions in $\dot W^{2,p}(\mathbb R^2)$,
with \emph{trace seminorm}
\begin{equation}\label{eq:trace-norm}
  \|f\|_{\dot W^{2,p}(E)}
  :=\inf\left\{\|D^2F\|_{L^p(\mathbb R^2)}:
          F\in\dot W^{2,p}(\mathbb R^2),\ F|_E=f\right\}.
\end{equation}

We first answer the question (i) for $m=n=2$ and $p\in(1,2)$.

\begin{theorem}\label{thm:main}
Let $p\in(1,2)$. For any set $E\subset\mathbb R^2$, there exists a
linear operator $T_{E,p}:\dot W^{2,p}(E)\to\dot W^{2,p}(\mathbb R^2)$
such that, for any $f\in\dot W^{2,p}(E)$,
\begin{equation}\label{eq:main}
  (T_{E,p}f)|_E=f
  \ \text{and}\ 
  \|D^2T_{E,p}f\|_{L^p(\mathbb R^2)}
  \leq C_p\|f\|_{\dot W^{2,p}(E)},
\end{equation}
where $C_p$ is a positive constant depending only on $p$.
\end{theorem}

\begin{remark}
There have been several recent results on the planar Sobolev extension
problem for $p\in(1,2)$.
\begin{enumerate}
\item[\textup{(i)}] The estimate in
\eqref{eq:main} reduces to that in \cite[Theorem~1]{DFRS} when $E$ is a
finite subset of a line
and to that in \cite[Theorem~1]{CIExample} when $E$ is one of the sets
constructed there from an equally spaced grid on one line and a finite
Cantor set on a parallel line.

\item[\textup{(ii)}] Carruth and Israel established a
quantitative equivalence between the planar Sobolev extension problem on
certain finite sets and the weighted Sobolev extension problem on trees
with bounded branching and radially decaying weights as in
\cite[Theorem~1]{CI}. This equivalence connects the planar problem with earlier
work on weighted trees by Fefferman and Klartag \cite{FK} and Bj\"orn et al.
\cite{BBGS}.

\item[\textup{(iii)}] It is worth pointing out that the operator in \cite{DFRS}
for finite subsets of a line can be chosen independently of $p\in(1,2)$ and that
the corresponding question for arbitrary finite planar sets was left
open (see \cite[Remark~1.1]{DFRS}).
However, Proposition~\ref{prop:two-exponents} shows that, for any two
distinct exponents $p,q\in(1,2)$, one cannot take $T_{E,p}=T_{E,q}$
in Theorem~\ref{thm:main} with bounds independent of $E$, even when
$E$ is restricted to finite subsets of two parallel lines.
\end{enumerate}
\end{remark}

For question (ii), we seek a characterization of \eqref{eq:trace-norm}
by linear functionals depending on few point values of $f$.
For a finite set $E\subset\mathbb R^2$, let $\ell$ be a linear functional on
the functions $f:E\to\mathbb R$. Since $f=\sum_{a\in E} f(a)\mathbf 1_{\{a\}}$,
it follows from linearity that
\[
  \ell(f)=\sum_{a\in E}\ell(\mathbf 1_{\{a\}})f(a),
\]
where $\mathbf 1_{\{a\}}$ denotes the indicator of $\{a\}$ on $E$. The
\emph{depth} of $\ell$ is defined by
\[
  \operatorname{depth}(\ell):=\#\{a\in E:\ell(\mathbf 1_{\{a\}})\ne0\}.
\]
Thus, $\ell(f)$ can be evaluated from the $\operatorname{depth}(\ell)$
point values of $f$ with nonzero coefficients. For Sobolev trace spaces,
this definition was given by Fefferman, Israel, and Luli \cite[Section~1]{FIL}.

For $p\in(n,\infty)$, the trace formula in \cite[Theorem~3]{FIL} has
\emph{assisted bounded depth}. Each trace functional is a linear
combination of a bounded number of point values of $f$ and values of
shared linear functionals called \emph{assists}. The sum of the depths
of the assists is at most $C\#E$, where $C$ depends only on $m$, $n$,
and $p$. Fefferman et al.\ \cite[p.\,72]{FIL} observed that, once the
coefficients are known, the trace formula can be evaluated in $O(\#E)$
operations by computing each assist once.
For further study of Sobolev trace formulae, we refer to
\cite{deBoorTrace,DrakeApproximate,EstevezTrace,Israel,ShvartsmanJets,ShvartsmanOneVariable}.

Fefferman, Israel, and Luli asked whether the assists in the trace formula
could be removed while retaining a uniform bound on the depth of the
trace functionals (see \cite[Section~1]{FIL}). For $m=n=2$ and
$p\in(2,\infty)$, Shvartsman \cite[Theorem~1.6]{Shvartsman} answered
this question by obtaining a trace formula with $O(\#E)$ linear
functionals of depth at most six. The following theorem gives the
corresponding result for $p\in(1,2)$.

\begin{theorem}\label{thm:trace}
Let $p\in(1,2)$, and let $E\subset\mathbb R^2$ be a nonempty finite set. Then
there exist linear functionals $\ell_1,\ldots,\ell_k$ on $\dot W^{2,p}(E)$
of depth at most six, with $1\leq k\leq C\#E$ for a positive constant
$C$ independent of $p$ and $E$, such that, for any $f\in\dot W^{2,p}(E)$,
\begin{equation}\label{eq:trace-functionals}
  \|f\|_{\dot W^{2,p}(E)}
  \sim \left[\sum_{\nu=1}^{k}|\ell_\nu(f)|^p\right]^{\frac{1}{p}},
\end{equation}
where the positive equivalence constants depend only on $p$.
\end{theorem}

\begin{remark}
\begin{enumerate}
\item[\textup{(i)}] The depth bound of six in Theorem~\ref{thm:trace} is
optimal even if the restriction $k\leq C\#E$ is removed
(see Proposition~\ref{prop:trace-depth-sharp}). For $p\in(2,\infty)$,
this proposition also shows that the depth bound of six in
Shvartsman's trace formula \cite[Theorem~1.6]{Shvartsman} is optimal.
The linear dependence of the number of functionals on $\#E$ is also
optimal. Indeed, if
$E$ contains three noncollinear points, then, by \eqref{eq:main} and
\eqref{eq:trace-functionals}, the kernel of the map
$f\mapsto(\ell_\nu(f))_{\nu=1}^k$ is the three-dimensional space of
restrictions of affine functions to $E$. From the rank-nullity theorem,
we deduce that this map has rank $\#E-3$ and hence $k\geq\#E-3$.

\item[\textup{(ii)}] For finite subsets $E$ of a line in $\mathbb R^2$, the
existence of a bounded-depth trace formula with $O(\#E)$ functionals
for $p\in(1,2)$ was proved by
Drake, Fefferman, Ren, and Skorobogatova \cite[Theorem~2]{DFRS}.
In their weighted formula, the functionals and weights are independent of $p$.
\end{enumerate}
\end{remark}

Let $\ell_1,\ldots,\ell_k$ be as in \eqref{eq:trace-functionals}.
For any $\nu\in\{1,\ldots,k\}$, let
$S_\nu:=\{a\in E:\ell_\nu(\mathbf 1_{\{a\}})\ne0\}$. Fix
$f\in\dot W^{2,p}(E)$. If
$F\in\dot W^{2,p}(\mathbb R^2)$ satisfies $F|_{S_\nu}=f|_{S_\nu}$, then
$\ell_\nu(f)=\ell_\nu(F|_E)$. By \eqref{eq:trace-functionals} and
\eqref{eq:trace-norm}, we find that
$|\ell_\nu(F|_E)|\lesssim\|D^2F\|_{L^p(\mathbb R^2)}$. Taking the infimum
over such $F$ and using \eqref{eq:trace-functionals} again, we obtain
\[
  \|f\|_{\dot W^{2,p}(E)}
  \sim \left[\sum_{\nu=1}^{k}|\ell_\nu(f)|^p\right]^{\frac{1}{p}}
  \leq \left[\sum_{\nu=1}^{k}\lambda_\nu
     \|f|_{S_\nu}\|_{\dot W^{2,p}(S_\nu)}^p\right]^{\frac{1}{p}},
\]
where the positive weights $\lambda_\nu$ are independent of $f$.
It is then natural to ask whether the reverse inequality holds with
a constant independent of $E$.
Such an equivalence would give a local characterization of the Sobolev
trace seminorm; that is, one could determine, up to a constant factor,
the least possible value of $\|D^2F\|_{L^p(\mathbb R^2)}$ subject to $F|_E=f$
by minimizing the same seminorm separately under each condition
$F|_{S_\nu}=f|_{S_\nu}$.

Indeed, the analogous equivalence is known to hold with the Sobolev trace seminorm replaced
by the $C^m$ trace norm and with $p=\infty$. Fefferman \cite[Theorem~1]{FeffermanFittingIII}
proved that, for any nonempty
finite set $E\subset\mathbb R^n$, there exist at most $C\#E$ subsets
$S_1,\ldots,S_L\subset E$ of at most $C$ points each, chosen
independently of $f$, such that, for any $f:E\to\mathbb R$,
\[
  \|f\|_{C^m(E)}
  \sim \max_{1\leq\nu\leq L}\|f|_{S_\nu}\|_{C^m(S_\nu)},
\]
where $C$ and the positive equivalence constants depend only on $m$
and $n$.
However, this does not hold in the Sobolev case with $m=n=2$.
More precisely, we prove the following theorem.

\begin{theorem}\label{thm:subset-trace}
Let $p\in(1,\infty)$. For any positive integer $N$, there exists a
finite set $E\subset\mathbb R^2$ satisfying $\#E\geq N$ such that, for any
$A\in[1,\infty)$, $L\in\mathbb N$, $S_1,\ldots,S_L\subset E$, and
$\lambda_1,\ldots,\lambda_L\in(0,\infty)$, if
\begin{equation}\label{eq:subset-trace}
 \|f\|_{\dot W^{2,p}(E)}^p
 \leq \sum_{\nu=1}^L\lambda_\nu\|f|_{S_\nu}\|_{\dot W^{2,p}(S_\nu)}^p
 \leq A\|f\|_{\dot W^{2,p}(E)}^p
\end{equation}
holds for any $f\in\dot W^{2,p}(E)$, then
\[
 \max_{1\leq\nu\leq L}\#S_\nu\geq c_p A^{-\frac{1}{\theta_p}}\#E,
\]
where $c_p$ is a positive constant depending only on $p$ and
\[
  \theta_p:=
  \begin{cases}
   p-1 &\text{if }p\in(1,2),\\
   \frac{1}{2} &\text{if }p\in[2,\infty).
  \end{cases}
\]
In particular, 
such sets $E$ can be chosen to lie on two parallel lines.
\end{theorem}

\begin{remark}
Theorem~\ref{thm:subset-trace} gives a negative answer to the question
posed by Fefferman, Israel, and Luli in \cite[p.\,72]{FIL}
when $m=n=2$ and $p\in(2,\infty)$.
They asked whether an equivalence of the form \eqref{eq:subset-trace}
using subsets of uniformly bounded cardinality holds for Sobolev
traces of order $m$ on finite subsets of $\mathbb R^n$ with $p\in(n,\infty)$.
\end{remark}

\noindent\textbf{Outline of the Proofs.} We sketch the main proofs for finite $E$ as follows.

\emph{Step 1: From a finite planar set $E$ to a weighted tree.}
A natural candidate for an extension $F$ of $f$ with nearly minimal
$\|D^2F\|_{L^p(\mathbb R^2)}^p$ is obtained by combining local affine interpolants.
To this end, we first localize $E$ using grids at successive scales and the
associated partitions of unity. We construct these partitions from cubic
B-splines and use their exact refinement identity to construct a weighted
tree [see \eqref{eq:refinement}]. Each vertex of positive depth $k$ is
associated with a grid point at level $k$.

Then we associate an affine polynomial with each vertex of the tree according
to the local distribution of the points of $E$.  For different
local point distributions, we consider the following three cases
(see Definition~\ref{def:spatial-index-cases}).

\emph{Case 1: Small vertex.} In this case, the points under consideration
lie in a ball whose radius is small relative to the grid scale. Thus,
we consider its ancestor grid and reduce this case to the latter two cases.

\emph{Case 2: Nonsmall but flat vertex.} In this case, the points under
consideration lie close to the line through two points of $E$. The
component of the gradient of the affine polynomial normal to this line
remains undetermined.

\emph{Case 3: Nonsmall and nonflat vertex.} In this case, we can choose 
three points in $E$ forming a triangle whose side lengths are bounded below by 
the grid scale and whose angles are bounded away from
zero. The values of $f$ at these three points determine the affine
polynomial $P$ uniquely. Let $B$ be the ball associated with the vertex,
$r$ its radius, and $F$ any extension of $f$. Using the affine
polynomial estimate in \cite[Lemma~2]{CI} and local affine approximation,
we obtain
\[
  r|\nabla P-(\nabla F)_B|\lesssim\int_B|D^2F(x)|\,d x,
\]
where $(\nabla F)_B$ denotes the average of $\nabla F$ on $B$
[see \eqref{eq:triangle-affine-approx}].

\emph{Step 2: From the weighted tree to a forest.}
By Step 1, we need to pay more attention to Case 2
to select a suitable gradient for the affine polynomials.
In Case 2, we write each admissible gradient as the orthogonal projection
of a free vector. The vertices carrying these free vectors form the
initial vertex set of a new graph. A term in \eqref{eq:edge-scalar}
comparing two free vectors gives an edge between their vertices. If a
term compares a free vector with a vector determined by $f$, then we
attach a new leaf with that value to the vertex carrying the free vector.
Thus, we obtain a forest, which is a collection of disjoint trees.
Moreover, in any tree of the forest with at least two new leaves, the
minimal subtree spanning the new leaves has precisely those leaves,
whose values depend linearly on $f$.

Therefore, the problem of choosing the gradients in Case 2 reduces to
extending the leaf values to these subtrees.

\emph{Step 3: Extension on finite weighted trees.} It remains to prove Theorem \ref{lem:scalar}.
Fefferman and Klartag obtained a bounded linear extension on complete
binary trees with weights depending only on depth
(see \cite[Theorem~1.1]{FK}). We draw on their idea of combining averages
over the leaf descendants of vertices at different depths
(see \cite[Section~2]{FK}). The main difference is that we use an energy-minimizing
height function to partition the leaves and construct the linear extension
by averaging the leaf values first within each part and then over height.

\begin{remark}
In dimensions $n\geq3$, the leaf value in Step~2 remains undetermined
because a point off the line in Case~2 fixes only one linear combination
of the free gradient components. For $m=2$ and
$p\in(\frac{n}{2},n)$, one possible approach is to use gradient information
from ancestor or descendant vertices to select these components.

For $n=2$ and $m\geq3$, the point values that determine the affine interpolant in
Step~1 may leave some coefficients of a polynomial of degree at most
$m-1$ undetermined. In this case, a possible approach is to refine
the classification in Step~1 by identifying which coefficients are
stably determined at each scale and then to select the remaining
coefficients jointly along the tree.
\end{remark}
The remainder of this article is organized as follows.
In Section~\ref{sec:scalar}, we establish linear extension and a trace
formula on finite weighted trees. Section~\ref{sec:partitions} constructs
the tree associated with the spline partitions of unity. In
Section~\ref{sec:selection}, we select the local affine polynomials and
estimate their energy. Section~\ref{sec:synthesis} gives the proofs of
the main theorems and the counterexamples.

We end this introduction by making some notational conventions.
Let $\mathbb{N}:=\{1,2,\ldots\}$.
For a measurable set $A$, $|A|$ denotes its Lebesgue measure.
Given a set $E \subset \mathbb{R}^n$, we denote its characteristic function
by $\mathbf{1}_E$. For a finite set $A$, we denote its cardinality by $\#A$.
The notation $f\lesssim g$ means that $f\leq Cg$ for some
constant $C\in(0,\infty)$. If both $f\lesssim g$ and $g\lesssim f$
hold, we write $f\sim g$. For a function $u$ integrable on a measurable
set $S$ of finite positive measure, let
$u_S:=\fint_Su(x)\,d x:=\frac{1}{|S|}\int_Su(x)\,d x$.
Finally, in all proofs we consistently retain the notation
introduced in the original theorem (or related statement).

\section{Linear Extension on Finite Weighted Trees}
\label{sec:scalar}

In this section, we establish a linear extension theorem and a trace formula
for finite weighted trees.

A \emph{graph} consists of a set of \emph{vertices} and a set of
\emph{edges}, where an edge is a two-element subset of the vertex set.
A nonempty sequence of distinct vertices is called a \emph{path} if any two
consecutive vertices form an edge. A graph with a nonempty finite
vertex set is called a \emph{finite tree} if any two distinct vertices
are joined by a unique path (see \cite[Sections~1.1--1.5]{Diestel}).
To avoid additional notation, we use the same notation $\mathcal T$
for a tree and its vertex set.
We write $[v,w]$ for the path from $v$ to $w$ in a tree, including both
endpoints.

For a finite tree $\mathcal T$, $v\in\mathcal T$ is called a \emph{leaf}
if $v$ belongs to exactly one edge. The unique vertex of a one-vertex tree
is also regarded as a leaf. We write $\partial\mathcal T$ for the set of
leaves of $\mathcal T$. The elements of $\mathcal T\setminus\partial\mathcal T$
are called \emph{interior vertices}.

A tree $\mathcal T$ with a fixed vertex $o\in\mathcal T$ is called a
\emph{rooted tree}, and $o$ is called the \emph{root} of $\mathcal T$.
For any $v\in\mathcal T\setminus\{o\}$, the unique vertex on
$[o,v]$ joined to $v$ by an edge is called the \emph{parent} of $v$ and
is denoted by $\pi(v)$. The vertex $v$ is called a \emph{child} of $\pi(v)$.
We write $(\pi(v),v)$ for the oriented edge from parent to child.
For any $v\in\mathcal T$, the number of edges in $[o,v]$ is
called the \emph{depth} of $v$, denoted by $|v|$. The vertices of
$[o,v]$, including $v$, are called the \emph{ancestors} of $v$.

A finite tree with positive edge weights is called a
\emph{finite weighted tree}. For any $v\in\mathcal T\setminus\{o\}$,
let $e:=(\pi(v),v)$ and denote by $c_e$ the weight of the edge
$\{\pi(v),v\}$. For any $u:\mathcal T\to\mathbb R$, we write
$\Delta_e u:=u(v)-u(\pi(v))$.
For $f:\partial\mathcal T\to\mathbb R$, a function $u:\mathcal T\to\mathbb R$ is called
an \emph{extension} of $f$ if $u|_{\partial\mathcal T}=f$.
For $p\in(1,\infty)$, the \emph{trace seminorm} of $f$ on $\partial\mathcal T$
is defined by
\[
 \|f\|_{\dot W^{1,p}(\partial\mathcal T)}^p
 :=\inf_{u|_{\partial\mathcal T}=f}\sum_e c_e|\Delta_e u|^p,
\]
where the sum is taken over the oriented edges of $\mathcal T$ and the
infimum is taken over all extensions of $f$ to $\mathcal T$
(see, for instance, \cite[Section~1]{CI} and \cite[(2)]{FK}).

\begin{theorem}\label{lem:scalar}
Let $p\in(1,\infty)$, and let $\mathcal T$ be a finite weighted tree with
at least one edge. There exists a linear extension operator $T$
such that, for any $f:\partial\mathcal T\to\mathbb R$, the function
$Tf:\mathcal T\to\mathbb R$ satisfies
\begin{equation}\label{eq:scalar-energy}
 (Tf)|_{\partial\mathcal T}=f\ \text{and}\
 \sum_e c_e|\Delta_e(Tf)|^p
 \lesssim \|f\|_{\dot W^{1,p}(\partial\mathcal T)}^p,
\end{equation}
where the implicit positive constant depends only on $p$.
\end{theorem}
\begin{remark}
For $p\in(1,\infty)$ and any finite weighted tree $\mathcal T$,
Theorem~\ref{lem:scalar} gives a linear operator extending functions from
$\partial\mathcal T$ to $\mathcal T$, with norm bounded by a constant
depending only on $p$. This gives
a negative answer to the conjecture posed by Fefferman and Klartag
\cite[p.\,3]{FK}. They conjectured that, for $p\ne2$, such a uniform
bound fails in general for weights that are not radially symmetric.
\end{remark}

\begin{proof}[Proof of Theorem~\ref{lem:scalar}]
If $\mathcal T$ consists of a single edge, then $\partial\mathcal T=\mathcal T$.
Thus, the identity extension $Tf:=f$ satisfies \eqref{eq:scalar-energy}.

For a tree with at least three vertices, we choose an interior vertex $o$
as the root and define
$\mathcal U:=\{u:\mathcal T\to\mathbb R: u(o)=0,\ u|_{\partial\mathcal T}=1,\
0\leq u\leq1\}$.
Clearly, $\mathcal U$ is nonempty and compact. Thus, we can choose
$h\in\mathcal U$ such that
\[
\sum_e c_e|\Delta_e h|^p=\min_{u\in\mathcal U}\sum_e c_e|\Delta_e u|^p.
\]
Since, for any function $u$ with $u(o)=0$ and $u|_{\partial\mathcal T}=1$,
the truncation $\widetilde u:=\min\{1,\max\{0,u\}\}$ satisfies
\[
 \sum_e c_e|\Delta_e h|^p
 \leq\sum_e c_e|\Delta_e\widetilde u|^p
 \leq\sum_e c_e|\Delta_e u|^p,
\]
it follows that $h$ minimizes $\sum_e c_e|\Delta_e u|^p$ among all
functions $u$ with $u(o)=0$ and $u|_{\partial\mathcal T}=1$.

We next prove that $h$ is strictly increasing along any path from $o$
to a leaf. For a fixed interior vertex $v\ne o$ and $t\in\mathbb R$, define
$h_t(v):=h(v)+t$ and $h_t(w):=h(w)$ for any $w\in\mathcal T\setminus\{v\}$.
Since $h_t(o)=0$ and $h_t|_{\partial\mathcal T}=1$, from the minimality
of $h$ under these conditions, it follows that the sum of the terms
depending on $t$ in $\sum_e c_e|\Delta_e h_t|^p$, namely
\[
 c_{(\pi(v),v)}|h(v)+t-h(\pi(v))|^p
 +\sum_{\pi(w)=v}c_{(v,w)}|h(w)-h(v)-t|^p,
\]
attains its minimum at $t=0$. By differentiating at $t=0$, we obtain
\begin{align}
 &c_{(\pi(v),v)}|h(v)-h(\pi(v))|^{p-2}[h(v)-h(\pi(v))]\notag\\
 &\quad=\sum_{\pi(w)=v}c_{(v,w)}|h(w)-h(v)|^{p-2}[h(w)-h(v)],
 \label{eq:tree-balance}
\end{align}
where $|s|^{p-2}s$ is understood to be zero at $s=0$.
Suppose that $h(v)=1$ at $v$. Since $0\leq h\leq1$,
from \eqref{eq:tree-balance}, it follows that
\[
 0\leq c_{(\pi(v),v)}[1-h(\pi(v))]^{p-1}
 =-\sum_{\pi(w)=v}c_{(v,w)}[1-h(w)]^{p-1}\leq0.
\]
Thus, $h(\pi(v))=1$. By iteration along $[v,o]$, we obtain $h(o)=1$,
which contradicts $h(o)=0$. Consequently, $h(v)<1$ at any interior vertex.
Note that, for any leaf $a$, $h(a)-h(\pi(a))=1-h(\pi(a))>0$. If
$h(w)-h(v)>0$ for any child $w$ of an interior vertex $v\ne o$,
then the right-hand side of \eqref{eq:tree-balance} is positive, which
implies that $h(v)-h(\pi(v))>0$. By induction from the leaves,
we conclude that $h$ is strictly increasing along any path from $o$ to a leaf.

For $v\in\mathcal{T}$, let $L_v:=\{a\in\partial\mathcal T:v\in[o,a]\}$.
We define
\[
 I_o:=\sum_{a\in\partial\mathcal T}c_{(\pi(a),a)}[1-h(\pi(a))]^{p-1}>0
\]
and the probability measure $\mu$ on $\partial\mathcal T$ by
$\mu(\{a\}):=\frac{c_{(\pi(a),a)}[1-h(\pi(a))]^{p-1}}{I_o}$ for any
$a\in\partial\mathcal T$.
For $t\in(0,1]$, consider the sets $L_v$ with
$v\in\mathcal T\setminus\{o\}$ and $h(\pi(v))<t\leq h(v)$.
For any $a\in\partial\mathcal T$, the first vertex $v$ on the path
from $o$ to $a$ with $h(v)\geq t$ is the unique vertex on that path
satisfying this condition. Define $A_t(a):=L_v$ for this vertex $v$.
Since $a\in L_v$ if and only if $v\in[o,a]$, the sets $L_v$ under
consideration partition $\partial\mathcal T$. Note that
$A_{t_2}(a)\subset A_{t_1}(a)$ for $0<t_1\leq t_2\leq1$.
For $t\leq0$, we take $A_t(a):=\partial\mathcal T$.
Fix $f:\partial\mathcal T\to\mathbb R$. For $t\in(-\infty,1]$ and
$a\in\partial\mathcal T$, let
\[
 E_t f(a):=\frac{1}{\mu(A_t(a))}\int_{A_t(a)}f\,d\mu.
\]
For $t\in[0,1)$ and $a\in\partial\mathcal T$, define
\[
 V(t,a):=\frac{1}{1-t}\int_{2t-1}^t E_s f(a)\,d s\ \text{and}\ V(1,a):=f(a).
\]
For $v\in\mathcal T$ and $a\in L_v$, let
\[
 (Tf)(v):=V(h(v),a).
\]
Then $T$ is a linear extension operator. Indeed, for an interior
vertex $v$ and $a,b\in L_v$, the equality $A_s(a)=A_s(b)$ for
$s\leq h(v)$ gives $E_s f(a)=E_s f(b)$ and hence $V(h(v),a)=V(h(v),b)$. Thus, $(Tf)(v)$
is well defined at interior vertices. For $v\in\partial\mathcal T$,
using $L_v=\{v\}$, $h(v)=1$, and the definition of $V$, we obtain
$(Tf)(v)=f(v)$ and hence is well defined in this case. 
Clearly, $T$ is linear.

We now prove the estimate in \eqref{eq:scalar-energy} for such $T$.
For any extension $u$ of $f$ to $\mathcal T$ and any
$a\in\partial\mathcal T$, we define $U(\cdot,a)$ on $[0,1]$ by
$U(h(v),a):=u(v)$ for $v\in[o,a]$,
with $U(\cdot,a)$ affine on $[h(\pi(v)),h(v)]$ for $v\in[o,a]\setminus\{o\}$.
Thus, for $h(\pi(v))<t<h(v)$ and $a\in L_v$, the slope of $U(\cdot,a)$
on $[h(\pi(v)),h(v)]$ gives
\[
 \partial_tU(t,a)=\frac{U(h(v),a)-U(h(\pi(v)),a)}{h(v)-h(\pi(v))}
 =\frac{u(v)-u(\pi(v))}{h(v)-h(\pi(v))}.
\]
For any $v\in\mathcal T\setminus\{o\}$, iterating \eqref{eq:tree-balance}
from $v$ to the leaves in $L_v$ yields
\[
 I_o\mu(L_v)=\sum_{a\in L_v}c_{(\pi(a),a)}[1-h(\pi(a))]^{p-1}
 =c_{(\pi(v),v)}[h(v)-h(\pi(v))]^{p-1}.
\]
By integrating $|\partial_tU|^p$ over $(h(\pi(v)),h(v))\times L_v$,
using this identity, and summing over $v\in\mathcal T\setminus\{o\}$,
we obtain
\begin{equation}\label{eq:tree-height-energy}
 I_o\int_0^1\|\partial_tU(t,\cdot)\|_{L^p(\mu)}^p\,d t
 =\sum_e c_e|\Delta_e u|^p.
\end{equation}
We now take $u=Tf$ in \eqref{eq:tree-height-energy}. Assume for the
moment that $V(\cdot,a)$ is absolutely continuous on $[0,1]$ for any
$a\in\partial\mathcal T$. For any $v\in\mathcal T\setminus\{o\}$,
$a\in L_v$, and $t\in(h(\pi(v)),h(v))$, the definition of $Tf$ and the
absolute continuity of $V(\cdot,a)$ give
\[
 \partial_tU(t,a)=\frac{V(h(v),a)-V(h(\pi(v)),a)}{h(v)-h(\pi(v))}
 =\frac{1}{h(v)-h(\pi(v))}\int_{h(\pi(v))}^{h(v)}\partial_sV(s,a)\,d s.
\]
Applying H\"older's inequality and
\eqref{eq:tree-height-energy}, we obtain
\begin{equation}\label{eq:tree-extension-by-derivative}
 \sum_e c_e|\Delta_e(Tf)|^p
 \leq I_o\int_0^1\|\partial_tV(t,\cdot)\|_{L^p(\mu)}^p\,d t.
\end{equation}
Now, we justify the absolute continuity used in
\eqref{eq:tree-extension-by-derivative}.
Fix $a\in\partial\mathcal T$. Using $|E_s f(a)|\leq\|f\|_{L^\infty(\mu)}$
for $s\in[-1,1]$, we obtain, for any $t,r\in[0,1]$,
\begin{align*}
 \left|\int_{2t-1}^t E_s f(a)\,d s-\int_{2r-1}^r E_s f(a)\,d s\right|
 &=\left|\int_r^t E_s f(a)\,d s-\int_{2r-1}^{2t-1} E_s f(a)\,d s\right|\\
 &\lesssim \|f\|_{L^\infty(\mu)}|t-r|.
\end{align*}
From this, we deduce that $V(\cdot,a)$ is Lipschitz on any compact
subinterval of $[0,1)$.
Since $A_s(a)=\{a\}$ for $s\in(h(\pi(a)),1]$, 
it follows that $V(t,a)=f(a)$ for $t\in(\frac{1+h(\pi(a))}{2},1]$.
Thus, $V(\cdot,a)$ is Lipschitz and hence absolutely continuous on $[0,1]$.
Differentiating the formula for $V$ gives, for almost every $t\in(0,1)$,
\begin{equation}\label{eq:tree-extension-derivative}
 \partial_t V(t,\cdot)=\frac{V(t,\cdot)+E_t f-2E_{2t-1}f}{1-t}.
\end{equation}

To estimate the right-hand side of \eqref{eq:tree-extension-by-derivative},
note that, for any $t\in(-\infty,1]$ and $g:\partial\mathcal T\to\mathbb R$,
\begin{equation}\label{eq:tree-average-norm}
 \|E_tg\|_{L^p(\mu)}\leq\|g\|_{L^p(\mu)}.
\end{equation}
We define
\[
 J(f):=\|f-E_0 f\|_{L^p(\mu)}^p
      +\int_0^1\frac{\|f-E_t f\|_{L^p(\mu)}^p}{(1-t)^p}\,d t.
\]
For $2t-1\leq s\leq t$ and $a\in\partial\mathcal T$, the inclusion
$A_s(a)\subset A_{2t-1}(a)$ implies that $E_{2t-1}f$ is constant on
$A_s(a)$ and hence
$E_s(E_{2t-1}f)(a)=E_{2t-1}f(a)$. Using \eqref{eq:tree-average-norm} for
$E_s$ with $g=f-E_{2t-1}f$ and \eqref{eq:tree-extension-derivative}, we obtain
\[
 \int_0^1\|\partial_tV(t,\cdot)\|_{L^p(\mu)}^p\,d t
 \lesssim \int_0^1\frac{\|f-E_{2t-1}f\|_{L^p(\mu)}^p}{(1-t)^p}\,d t
 \lesssim J(f),
\]
where the last inequality used the substitution $s=2t-1$ and
$E_s=E_0$ for $s\leq0$. From this estimate and
\eqref{eq:tree-extension-by-derivative}, we deduce that
\begin{equation}\label{eq:tree-energy-comparison}
 \sum_e c_e|\Delta_e(Tf)|^p\lesssim I_oJ(f),
\end{equation}
where the implicit positive constant depends only on $p$.

By \eqref{eq:tree-energy-comparison} and the definition of the trace
seminorm, it remains to prove that, for any extension $u$ of $f$ to $\mathcal T$,
\begin{equation}\label{eq:tree-J-energy}
 I_oJ(f)\lesssim\sum_e c_e|\Delta_e u|^p,
\end{equation}
where the implicit positive constant depends only on $p$. Indeed, for $U$
associated with $u$ in \eqref{eq:tree-height-energy}, $U(t,\cdot)$ is constant
on $A_t(a)$ for any $a\in\partial\mathcal T$ and $t\in[0,1)$, and hence
$E_tU(t,\cdot)=U(t,\cdot)$. Using \eqref{eq:tree-average-norm} with
$g=f-U(t,\cdot)$ and $U(1,\cdot)=f$, we obtain
\[
 \|f-E_t f\|_{L^p(\mu)}\leq2\|f-U(t,\cdot)\|_{L^p(\mu)}
 \leq2\int_t^1\|\partial_sU(s,\cdot)\|_{L^p(\mu)}\,d s.
\]
Applying Hardy's integral
inequality (see \cite[Theorem~327]{HLP}), and using
\eqref{eq:tree-height-energy}, we obtain \eqref{eq:tree-J-energy},
which further implies \eqref{eq:scalar-energy}.
This completes the proof of Theorem~\ref{lem:scalar}.
\end{proof}

The next proposition gives a local characterization of
$\|f\|_{\dot W^{1,p}(\partial\mathcal T)}^p$ in terms of two-point
subsets, analogous to the equivalence \eqref{eq:subset-trace}
considered in Theorem~\ref{thm:subset-trace}.

\begin{proposition}\label{lem:tree-pairs}
Let $p\in(1,\infty)$, and let $\mathcal T$ be a finite weighted tree.
There exist nonnegative weights $\omega_{ab}$ on unordered pairs $\{a,b\}$ of distinct
leaves, depending only on $p$ and $\mathcal T$,
such that, for any $f:\partial\mathcal T\to\mathbb R$,
\begin{equation}\label{eq:tree-pairs}
 \|f\|_{\dot W^{1,p}(\partial\mathcal T)}^p
 \sim \sum_{\{a,b\}\subset\partial\mathcal T,\,a\ne b}\omega_{ab}|f(a)-f(b)|^p,
\end{equation}
where the positive equivalence constants depend only on $p$.
\end{proposition}

\begin{proof}
If $\mathcal T$ consists of a single vertex, then both sides of
\eqref{eq:tree-pairs} are zero. If $\mathcal T$ consists of a single edge
$\{a,b\}$, then both sides of \eqref{eq:tree-pairs} equal
$c_{\{a,b\}}|f(a)-f(b)|^p$ with $\omega_{ab}:=c_{\{a,b\}}$.

For a tree with at least three vertices, let $I_o$, $\mu$, $A_t(a)$,
$E_tf$, and $J(f)$ be as in the proof of Theorem~\ref{lem:scalar}.
By the definition of the trace seminorm, \eqref{eq:tree-energy-comparison},
and \eqref{eq:tree-J-energy},
we obtain $I_oJ(f)\sim\|f\|_{\dot W^{1,p}(\partial\mathcal T)}^p$.
For any $t\in[0,1]$, using the averages $E_tf$ and summing over
the distinct sets $A=A_t(a)$ with $a\in\partial\mathcal T$, we obtain
\begin{align*}
 \|f-E_tf\|_{L^p(\mu)}^p
 &\sim \sum_A\frac{1}{\mu(A)}\int_A\int_A
 |f(a)-f(b)|^p\,d\mu(a)\,d\mu(b)\\
 &=2\sum_{\{a,b\}\subset\partial\mathcal T,\,a\ne b}
 \frac{\mathbf 1_{\{b\in A_t(a)\}}}{\mu(A_t(a))}
 \mu(\{a\})\mu(\{b\})|f(a)-f(b)|^p,
\end{align*}
where the implicit positive constants depend only on $p$ and the
factor $2$ comes from counting both $(a,b)$ and $(b,a)$ for any
pair of distinct leaves. Since $A_0(a)=\partial\mathcal T$ and
$\mu(\partial\mathcal T)=1$, from the definition of $J(f)$, it follows that
\[
 I_oJ(f)\sim\sum_{\{a,b\}\subset\partial\mathcal T,\,a\ne b}
 \omega_{ab}|f(a)-f(b)|^p,
\]
where, for any unordered pair $\{a,b\}$ of distinct leaves,
\[
 \omega_{ab}=2I_o\mu(\{a\})\mu(\{b\})
 \left[1+\int_0^1
 \frac{\mathbf 1_{\{b\in A_t(a)\}}}{(1-t)^p\mu(A_t(a))}\,d t\right].
\]
Since $A_t(a)=\{a\}$ for $t$ sufficiently close to $1$, the integral in $\omega_{ab}$
is finite. This completes the proof of Proposition~\ref{lem:tree-pairs}.
\end{proof}

\section{The Tree Associated with the Partitions of Unity}
\label{sec:partitions}

This section is devoted to constructing the tree from the spline
partitions of unity and establishing its geometric properties.

Let $E\subset\mathbb R^2$ be finite.
Since the zero and constant extensions to $\mathbb R^2$ satisfy \eqref{eq:main}
for $E=\emptyset$ and $\#E=1$, respectively, without loss of generality, we
may assume that $\#E\geq2$. For any
$k\in\mathbb Z$, let
$r_k:=16^{-k}\diam E.$
Let $K:=4100$, and let $J$ be the least positive integer such that
\begin{equation}\label{eq:J}
  2Kr_J<\min_{\genfrac{}{}{0pt}{}{a,b\in E}{a\ne b}}|a-b|.
\end{equation}

For $k\in\{1,\ldots,J\}$, the \emph{spatial indices} at level $k$ form
the set $I_k:=\{k\}\times r_k\mathbb Z^2$.
For any $i\in I_k$, we write $z_i$ for its second component.
To construct the partition of unity at level $k$, we use the
\emph{centered cubic cardinal B-spline} $\varphi$, obtained by
convolving four copies of $\mathbf 1_{[-\frac{1}{2},\frac{1}{2})}$.
Recall that $\varphi\in C^2(\mathbb R)$, $\supp\varphi=[-2,2]$, and
\[
 \sum_{m\in\mathbb Z}\varphi(t-m)=1
\]
for any $t\in\mathbb R$ (see \cite[Sections~3.12--3.14]{Schoenberg}).
We choose a nonnegative $\rho\in C_{\mathrm{c}}^\infty(B(\mathbf{0},\frac{r_J}{10}))$
with integral one. For any $i\in I_k$ and $x=(x_1,x_2)\in\mathbb R^2$, writing
$z_i=(z_{i,1},z_{i,2})$ and denoting the integration variable by
$y=(y_1,y_2)$, we define
\[
 \psi_i(x):=\int_{\mathbb R^2}\rho(y)
 \prod_{m=1}^2\varphi\left(\frac{x_m-y_m-z_{i,m}}{r_k}\right)\,d y .
\]
Using these, we obtain, for any $i\in I_k$ and $s\in\{0,1,2\}$,
\begin{equation}\label{eq:psi}
 \sum_{j\in I_k}\psi_j=1,\quad
 \supp\psi_i\subset B(z_i,4r_k),\quad
 |D^s\psi_i|\lesssim r_k^{-s}.
\end{equation}
An advantage of using the cubic B-spline $\varphi$ is that it satisfies
the dyadic refinement identity
\[
 \varphi(t)=\frac{1}{8}\sum_{\ell=-2}^{2}\binom{4}{\ell+2}\varphi(2t-\ell)
\]
for any $t\in\mathbb R$ (see \cite[(2.2)]{Zorin}). Iterating this identity
gives an expansion of $\varphi(t)$ in terms of $\varphi(16t-\ell)$
with $\ell\in\mathbb Z$. Applying this expansion to both factors in
the definition of $\psi_i$ to pass from $r_k$ to $r_{k+1}=2^{-4}r_k$,
we obtain nonnegative coefficients $c_{i,j}$ such that, for any
$k\in\{1,\ldots,J-1\}$, $i\in I_k$, and $j\in I_{k+1}$,
\begin{equation}\label{eq:refinement}
 \psi_i=\sum_{j\in I_{k+1}}c_{i,j}\psi_j\ \text{and}\
 \sum_{i\in I_k}c_{i,j}=1.
\end{equation}

A spatial index $i\in I_k$ with $k\in\{1,\ldots,J\}$ is said to be
\emph{active} if $\dist(z_i,E)\leq40r_k$.
At level $k=0$, we introduce a single active index $o$, choose $z_o\in E$,
and write $I_0:=\{o\}$ and $\psi_o\equiv1$. In this case, \eqref{eq:psi} implies 
that both identities in \eqref{eq:refinement} hold at $k=0$ with $c_{o,j}:=1$ for
any $j\in I_1$.
Moreover, using \eqref{eq:refinement} and \eqref{eq:psi}, we obtain, for any
$k\in\{1,\ldots,J-1\}$, $i\in I_k$, and $j\in I_{k+1}$ with $c_{i,j}\ne0$,
\begin{equation}\label{eq:refinement-support}
 \supp\psi_j\subset\supp\psi_i\ \text{and}\
 |z_i-z_j|\leq4(r_k+r_{k+1})\leq5r_k.
\end{equation}
For any pair $i,j$ as in \eqref{eq:refinement-support}, if $j$ is active,
then $i$ is active because $\dist(z_i,E)\leq|z_i-z_j|+\dist(z_j,E)
\leq5r_k+40r_{k+1}<40r_k$.

Inspired by this, we construct the tree as follows.
The root of $\mathcal T$ is the empty sequence $\emptyset$, and
$i(\emptyset):=o$. For any $k\in\{1,\ldots,J\}$, the vertices of depth $k$
are the sequences
$v=(i_1,\ldots,i_k)$ of active indices with $i_\ell\in I_\ell$ for
$1\leq\ell\leq k$ and $c_{i_\ell,i_{\ell+1}}\ne0$ for $1\leq\ell<k$.
We join any such $v$ to its parent $\pi(v)$, obtained by deleting the last
entry of $v$.
For any nonroot vertex $v=(i_1,\ldots,i_k)$, we denote its last entry by
$i(v):=i_k$. Clearly, $\mathcal T$ is a finite tree.

Let $b_{\emptyset}:=m_{\emptyset}:=1$. For any nonroot vertex $v$, let
\begin{equation}\label{eq:mass-function}
 b_v:=b_{\pi(v)}c_{i(\pi(v)),i(v)}\ \text{and}\
 m_v:=b_v\psi_{i(v)} .
\end{equation}

Next, we record some useful estimates and 
geometric properties related to the tree $\mathcal{T}$ due to 
the properties of partitions of unity \eqref{eq:psi}.

\begin{remark}
Distinct vertices of $\mathcal T$ may have the same spatial index.
\end{remark}

The following lemma gives derivative bounds for $m_v$ and estimates
sums of $b_v$ over vertices with a given spatial index.
\begin{lemma}\label{lem:product-weights}
Let $\mathcal T$ be the rooted tree constructed above. Then the following statements hold.
\begin{enumerate}[\normalfont(i)]
\item For any $v\in\mathcal T\setminus\{\emptyset\}$ and $s\in\{0,1,2\}$,
$|D^s m_v|\lesssim b_vr_{|v|}^{-s}\mathbf 1_{B(z_{i(v)},4r_{|v|})},$
where the implicit positive constant is absolute.
\item For any active index $i$,
$\sum_{v:\,i(v)=i}b_v=1.$
\item For any $u\in\mathcal T$ and any active index $i$,
\[
 \sum_{\genfrac{}{}{0pt}{}{u\in[\emptyset,v]}{i(v)=i}}b_v\leq b_u.
\]
\end{enumerate}
\end{lemma}

\begin{proof}
The definition of $m_v$ in \eqref{eq:mass-function} and the
bounds in \eqref{eq:psi} give \textup{(i)}.
We prove \textup{(ii)} and \textup{(iii)} by induction on the level of
the spatial index. Fix $u\in\mathcal T$. For an active index $i$ at a
level at most $|u|$, the sum in \textup{(iii)} equals $b_u$ if $i=i(u)$
and zero otherwise. For any active $j\in I_k$ with
$k\in\{|u|+1,\ldots,J\}$, using \eqref{eq:mass-function}, we obtain
\begin{equation}\label{eq-ind}
 \sum_{\genfrac{}{}{0pt}{}{u\in[\emptyset,v]}{i(v)=j}}b_v
 =\sum_i c_{i,j}\sum_{\genfrac{}{}{0pt}{}{u\in[\emptyset,w]}{i(w)=i}}b_w,
\end{equation}
where the sum over $i$ is taken over the active indices in $I_{k-1}$
with $c_{i,j}\ne0$. Since any $i\in I_{k-1}$ with $c_{i,j}\ne0$ is active,
from \eqref{eq:refinement} it follows that $\sum_i c_{i,j}=1$. Thus, if
the inner sums in \eqref{eq-ind} are at most $b_u$, then its right-hand
side is at most $b_u\sum_i c_{i,j}=b_u$, which proves \textup{(iii)} by
induction.

For \textup{(ii)}, note that $\sum_{v:\,i(v)=o}b_v=b_{\emptyset}=1$.
Let $k\in\{1,\ldots,J\}$ and suppose that $\sum_{w:\,i(w)=i}b_w=1$
for any active $i\in I_{k-1}$. By \eqref{eq-ind} with $u=\emptyset$,
we obtain, for any active $j\in I_k$,
\[
 \sum_{v:\,i(v)=j}b_v=\sum_i c_{i,j}=1.
\]
Thus, \textup{(ii)} follows from induction on $k$.
This completes the proof of Lemma~\ref{lem:product-weights}.
\end{proof}

For any $k\in\{0,\ldots,J\}$ and any active index $i\in I_k$,
let $B_i:=B(z_i,Kr_k)$ and $E_i:=E\cap B_i$. Then $E_o=E$,
and \eqref{eq:J} implies that $E_i$ is a singleton for any active $i\in I_J$.
Throughout what follows, we use a fixed total order on $E$.
We next study the geometry of $E_i$ and $B_i$, including their
relations at adjacent vertices of $\mathcal T$. To this end, we introduce
the following definition, motivated by
\cite{DFRS,Israel,FrerickJordaWengenroth}.

\begin{definition}\label{def:spatial-index-cases}
For any $k\in\{0,\ldots,J\}$ and any active index $i\in I_k$, we write
$a_i$ for the first point of $E_i$ and $a_i'$ for the first point
attaining $\max_{a\in E_i}|a-a_i|$. With $\varepsilon:=10^{-3}$, the
index $i$ falls into exactly one of the following cases.
\begin{enumerate}[(i)]
\item\label{case:small} $|a_i'-a_i|<\varepsilon r_k$. The index $i$ is said to be \emph{small}.
\item\label{case:secant} $|a_i'-a_i|\geq\varepsilon r_k$ and any point of $E_i$
has distance less than $\varepsilon r_k$ from the line through
$a_i$ and $a_i'$.
\item\label{case:triangle} $|a_i'-a_i|\geq\varepsilon r_k$ and some point of $E_i$
has distance at least $\varepsilon r_k$ from this line. Let $a_i''$
be the first such point.
\end{enumerate}
An index $i$ is said to be \emph{flat} if it satisfies \textup{(\ref*{case:small})}
or \textup{(\ref*{case:secant})}. A vertex $v$ is said to be \emph{small}
(respectively, \emph{flat}) if its spatial index $i(v)$ is small
(respectively, flat).
\end{definition}

For any vertex $v$ with $\pi(v)=\emptyset$, $z_o\in E$ and
$\dist(z_{i(v)},E)\leq40r_1$ give $|z_{i(v)}-z_o|\leq r_0+40r_1\leq5r_0$.
Using this and \eqref{eq:refinement-support}, we obtain, for any
nonroot vertex $v$,
\begin{equation}\label{eq:adjacent-centers}
 |z_{i(v)}-z_{i(\pi(v))}|\leq5r_{|\pi(v)|}.
\end{equation}
This bound gives $B_{i(v)}\subset B_{i(\pi(v))}$ and an absolute bound
on the number of children of any vertex.

The root is nonsmall since
$|a_o'-a_o|\geq\frac{r_0}{2}$. For any nonroot vertex $v$ with $\pi(v)$ small,
\begin{equation}\label{eq:same-cluster}
 E_{i(v)}=E_{i(\pi(v))} .
\end{equation}
Indeed, a point $a\in E$ minimizing $|a-z_{i(v)}|$ satisfies
$|a-z_{i(v)}|\leq40r_{|v|}$ because $i(v)$ is active.
Thus, $a\in E_{i(v)}\subset E_{i(\pi(v))}$.
Using $\diam E_{i(\pi(v))}\leq2\varepsilon r_{|\pi(v)|}$ and
$r_{|\pi(v)|}=16r_{|v|}$, we obtain, for any $b\in E_{i(\pi(v))}$,
\[
 |b-z_{i(v)}|\leq|b-a|+|a-z_{i(v)}|\leq(40+32\varepsilon)r_{|v|}<Kr_{|v|} .
\]
Thus, $E_{i(\pi(v))}\subset E_{i(v)}$, which gives \eqref{eq:same-cluster}.

Let $(S_k)_{k=-6}^J$ be an increasing sequence of maximal
$\frac{\varepsilon r_k}{4}$-separated subsets of $E$.
From the maximality of $S_k$, it follows that, for any nonsmall index $i$
at level $k\geq1$, there exist $b,b'\in S_k$ such that
$|b-a_i|,|b'-a_i'|\leq\frac{\varepsilon r_k}{4}$. Using these 
and $\varepsilon r_k\leq|a_i-a_i'|\leq2Kr_k$,
we obtain
\[
 \frac{\varepsilon r_k}{2}\leq|b-b'|
 \leq(2K+1)r_k<\frac{\varepsilon r_{k-7}}{4}.
\]
Since $S_{k-7}$ is $\frac{\varepsilon r_{k-7}}{4}$-separated and
$b,b'\in B(z_i,(K+1)r_k)$, it follows that at least one of $b,b'$ belongs to
$(S_k\setminus S_{k-7})\cap B(z_i,(K+1)r_k)$.
Using $z_i\in r_k\mathbb Z^2$ for $i\in I_k$ and $S_{k-7}\subset S_k$,
we obtain
\begin{align}
 \#\{i:i\text{ is a nonsmall spatial index}\}
 &\leq 1+\sum_{k=1}^J\sum_{b\in S_k\setminus S_{k-7}}
 \#\left[\mathbb Z^2\cap B\left(\frac{b}{r_k},K+1\right)\right]\notag\\
 &\lesssim 1+\sum_{k=1}^J(\#S_k-\#S_{k-7})\leq 1+7\#E\lesssim\#E.\label{eq:trace-index-count}
\end{align}

An edge $(u,v)$ is said to be \emph{marked} if at least one of $u$ and $v$
is flat. Let $\mathcal I$ be the set of all spatial indices of the endpoints
of marked edges, together with the level-zero index $o$.

\begin{lemma}\label{lem:balls}
For any $k\in\{0,\ldots,J\}$ and any $i\in\mathcal I\cap I_k$, there exists
a ball $V_i\subset B(z_i,Cr_k)$ with $|V_i|\sim r_k^2$ such that, for any $x\in V_i$,
\begin{equation}\label{eq:distance-balls}
 \dist(x,E)\sim r_k.
\end{equation}
Moreover, $\sum_{i\in\mathcal I}\mathbf 1_{V_i}\lesssim1$. The positive constant $C$
and the implicit positive constants are absolute.
\end{lemma}

\begin{proof}
We first construct the balls $V_i$ and verify \eqref{eq:distance-balls}.
For any $k\in\{0,\ldots,J\}$ and any $i\in\mathcal I\cap I_k$ with
$i=o$ or $i$ flat, we choose a line $L$ through $a_i$ such that
$\dist(a,L)\leq r_k$ for any $a\in E_i$. For $i=o$, any line through $a_o$
has this property because $r_0=\diam E$. For flat $i$, such a line exists
by Definition~\ref{def:spatial-index-cases}. Let $n$ be a unit normal to
$L$ with $(z_i-a_i)\cdot n\geq0$. We take $V_i:=B(z_i+4r_kn,r_k)$, which
satisfies $V_i\subset B(z_i,5r_k)$ and $|V_i|\sim r_k^2$. For any $x\in V_i$,
$(x-a_i)\cdot n\geq(z_i-a_i)\cdot n+3r_k\geq3r_k$, and hence
$\dist(x,L)\geq3r_k$. Using these estimates, we obtain
\[
 2r_k\leq\min\left\{\dist(x,L)-r_k,\ Kr_k-|x-z_i|\right\}
 \leq\dist(x,E)\leq |x-z_i|+\dist(z_i,E)\leq45r_k,
\]
where the second inequality used $\dist(a,L)\leq r_k$ for $a\in E_i$ and
$|a-z_i|\geq Kr_k$ for $a\in E\setminus B_i$, and the last used that $i$
is active.

For any $k\in\{1,\ldots,J\}$ and any nonflat $i\in\mathcal I\cap I_k$,
we choose a marked edge with spatial indices $i$ and $j$ at its endpoints.
Then $j$ is flat and belongs
to $I_\ell$ with $|k-\ell|=1$. We take $V_i:=V_j$. Using
\eqref{eq:adjacent-centers} and $r_\ell\sim r_k$, we obtain, for any $x\in V_i$,
\[
 |x-z_i|\leq |x-z_j|+|z_j-z_i|\lesssim r_k,\quad
 |V_i|\sim r_\ell^2\sim r_k^2,\quad
 \dist(x,E)\sim r_\ell\sim r_k.
\]

It remains to prove that $\sum_{i\in\mathcal I}\mathbf 1_{V_i}\lesssim1$.
For any $x\in\mathbb R^2$ and any $k\in\{1,\ldots,J\}$, the inclusion
$V_i\subset B(z_i,Cr_k)$ and $z_i\in r_k\mathbb Z^2$ give
\[
 \#\{i\in\mathcal I\cap I_k:x\in V_i\}
 \leq\#\left[\mathbb Z^2\cap B\left(\frac{x}{r_k},C\right)\right]\lesssim1.
\]
If $x\in V_i$ for some $i\in\mathcal I\cap I_k$, then $r_k\sim\dist(x,E)$
by \eqref{eq:distance-balls}. Since $r_k=16^{-k}r_0$, it follows that only
a bounded number of levels contribute.
Using the above count at these levels and including $i=o$, we obtain
$\sum_{i\in\mathcal I}\mathbf 1_{V_i}(x)\lesssim1$.
This completes the proof of Lemma~\ref{lem:balls}.
\end{proof}

For a ball $B=B(z,r)$ and $F\in W^{2,1}(B)$ with its continuous
representative,  for any $x\in\mathbb R^2$, let
\begin{equation}\label{eq:local-affine}
 L_{B,F}(x):=F(z)+(\nabla F)_B\cdot(x-z).
\end{equation}
By \cite[Lemma~2.1]{BKK}, we obtain
\begin{equation}\label{eq:local-poincare}
 \|F-L_{B,F}\|_{L^\infty(B)}\lesssim\int_B |D^2F| ,
\end{equation}
where the implicit positive constant is absolute.

\begin{lemma}\label{lem:local-triangle}
Let $k\in\{0,\ldots,J\}$, and let $i\in I_k$ satisfy
Definition~\ref{def:spatial-index-cases}\textup{(\ref*{case:triangle})}.
Let $C_0\in(0,\infty)$. Suppose that $B=B(z,r)$ is a ball satisfying
$a_i,a_i',a_i''\in B$ and $r\leq C_0r_k$. For $F\in W^{2,1}(B)$,
let $P_i$ be the affine polynomial satisfying $P_i(a)=F(a)$ for any
$a\in\{a_i,a_i',a_i''\}$. Then
\begin{equation}\label{eq:triangle-affine-approx}
 \|P_i-L_{B,F}\|_{L^\infty(B)}+r|\nabla(P_i-L_{B,F})|
 \lesssim\int_B|D^2F|,
\end{equation}
where the implicit positive constant depends only on $C_0$.
\end{lemma}

\begin{proof}
Let $\Delta$ be the triangle with vertices $a_i$, $a_i'$, and $a_i''$.
From the lower bounds for the base $|a_i'-a_i|$ and the corresponding
height in Definition~\ref{def:spatial-index-cases}\textup{(\ref*{case:triangle})},
we deduce that
$2|\Delta|\geq\varepsilon^2r_k^2$. For any angle $\theta$ of $\Delta$,
the lengths $s$ and $t$ of its adjacent sides satisfy $s,t\leq 2r$ because
the vertices lie in $B$. Using $2|\Delta|=st\sin\theta$ and $r\leq C_0r_k$,
we obtain
\[
 \min\{s,t\}\geq\frac{|\Delta|}{r}\geq\frac{\varepsilon^2r}{2C_0^2}
 \ \text{and}\ 
 \theta\geq\sin\theta=\frac{2|\Delta|}{st}\geq\frac{\varepsilon^2}{4C_0^2}.
\]
Applying the affine polynomial estimate (see \cite[Lemma~2]{CI}) to
$P_i-L_{B,F}$ with $\eta=\frac{\varepsilon^2}{4C_0^2}$, we obtain
\begin{align*}
 \|P_i-L_{B,F}\|_{L^\infty(B)}+r|\nabla(P_i-L_{B,F})|
 &\lesssim \max_{a\in\{a_i,a_i',a_i''\}}|F(a)-L_{B,F}(a)|\\
 &\leq\|F-L_{B,F}\|_{L^\infty(B)}\lesssim\int_B|D^2F|,
\end{align*}
where the first inequality also used $P_i(a)=F(a)$ at the three vertices
and the last used \eqref{eq:local-poincare}.
This completes the proof of Lemma~\ref{lem:local-triangle}.
\end{proof}

\section{Selection and Energy of Local Affine Polynomials}
\label{sec:selection}

In this section, we make a linear choice of the local affine polynomials
and estimate their energy in terms of the trace seminorm.
Throughout this section, we use the tree $\mathcal T$ constructed in
Section~\ref{sec:partitions} and the notation introduced there.

For $f:E\to\mathbb R$ and a vertex $v$, we consider affine functions of the form
\begin{equation}\label{eq:polynomial}
  P_v=f(a_{i(v)})+G_v\cdot(\cdot-a_{i(v)}),
\end{equation}
where $a_{i(v)}$ is the first point of $E_{i(v)}$ in the fixed total order on $E$.

\begin{definition}\label{def:admissible-family}
A family $P=\{P_v\}_{v\in\mathcal T}$ of the form \eqref{eq:polynomial}
is said to be \emph{admissible} for $f$ if, for any vertex $v$, the following
conditions hold.
\begin{enumerate}[\normalfont(i)]
\item If $i(v)$ satisfies Definition~\ref{def:spatial-index-cases}\textup{(\ref*{case:small})},
then $G_v=G_{\pi(v)}$.
\item If $i(v)$ satisfies Definition~\ref{def:spatial-index-cases}\textup{(\ref*{case:secant})},
then $P_v(a_{i(v)}')=f(a_{i(v)}')$.
\item If $i(v)$ satisfies Definition~\ref{def:spatial-index-cases}\textup{(\ref*{case:triangle})},
then $P_v(a_{i(v)}')=f(a_{i(v)}')$ and $P_v(a_{i(v)}'')=f(a_{i(v)}'')$.
\end{enumerate}
\end{definition}

For fixed $f$, \eqref{eq:polynomial} gives $P_v(a_{i(v)})=f(a_{i(v)})$
and determines $P_v$ once $G_v$ is given. By iterating the equality in
Definition~\ref{def:admissible-family}\textup{(i)}, we find that the gradient
at a small vertex equals that at its nearest nonsmall ancestor.
In \textup{(ii)}, the identity
$G_v\cdot(a_{i(v)}'-a_{i(v)})=f(a_{i(v)}')-f(a_{i(v)})$ determines the
component of $G_v$ along the line through $a_{i(v)}$ and $a_{i(v)}'$.
In \textup{(iii)}, $P_v$ is determined by $i(v)$ and $f$ because it
agrees with $f$ at three noncollinear points. We use the following energy
to choose the normal components of the gradients in \textup{(ii)}.

Let $\mathcal A$ be the set of all marked edges of $\mathcal T$.
For any family $P$ of the form \eqref{eq:polynomial}, we define its \emph{energy} by
\begin{equation}\label{eq:jet-energy}
  \mathcal E(P):=\sum_{(\pi(v),v)\in\mathcal A}b_v
  \left[r_{|v|}^{2-p}|G_v-G_{\pi(v)}|^p+
        r_{|v|}^{2-2p}|(P_v-P_{\pi(v)})(a_{i(v)})|^p\right],
\end{equation}
where $b_v$ is as in \eqref{eq:mass-function}.

\begin{lemma}\label{lem:selection}
Let $p\in(1,2)$, and let $E\subset\mathbb R^2$ be finite with $\#E\geq2$.
Then the following statements hold.
\begin{enumerate}
\item[\textup{(i)}] There exists a linear map $\mathcal P$ such that, for any
$f:E\to\mathbb R$, $\mathcal P f=(P_v)_{v\in\mathcal T}$ is an admissible family of affine
polynomials of the form \eqref{eq:polynomial}
satisfying
\[
  \mathcal E(\mathcal P f)\lesssim\inf_{\widetilde P}\mathcal E(\widetilde P).
\]
\item[\textup{(ii)}] There exist a finite set $\Lambda$ of linear
functionals of depth at most three, linear functionals
$\eta_1,\ldots,\eta_{k_0}$ of depth at most six, and weights $w_{ab}\geq0$
for unordered pairs $\{a,b\}\subset\Lambda$ with $a\ne b$ such that
$\#\Lambda+k_0\leq C\#E$ and, for any $f:E\to\mathbb R$,
\begin{equation}\label{eq:marked-pairs}
  \inf_{\widetilde P}\mathcal E(\widetilde P)
  \sim \sum_{\nu=1}^{k_0}|\eta_\nu(f)|^p
      +\sum_{\{a,b\}\subset\Lambda}w_{ab}|a(f)-b(f)|^p .
\end{equation}
\end{enumerate}
Here both infima are taken over all admissible families for $f$,
the positive constant $C$ is independent of $E$ and $p$, and the implicit
positive constant in \textup{(i)} and the positive equivalence constants
in \eqref{eq:marked-pairs} depend only on $p$.
\end{lemma}

\begin{proof}
Fix $f:E\to\mathbb R$.
We prove \textup{(i)} in the following three steps.

\emph{Step 1:} For any nonsmall vertex $w$, let $S_w$ consist of
$a_{i(w)}$ and $a'_{i(w)}$, together with $a''_{i(w)}$ if it exists.
For any nonsmall vertex $w$, let $t_w$ be the unit vector from $a_{i(w)}$
to $a'_{i(w)}$, and let $n_w$ be a unit vector orthogonal to $t_w$.
Let $P$ be any admissible family, which implies that
$P_w|_{S_w}=f|_{S_w}$. If $\#S_w=3$, then the gradient $G_w$ is 
determined uniquely by $f$ on $S_w$. If $\#S_w=2$, then only the component
of $G_w$ along $t_w$ is determined by $f$ on $S_w$, and hence
$G_w\in L_w$, where
\[
 L_w:=\left\{g\in\mathbb R^2:t_w\cdot g=
 \frac{f(a'_{i(w)})-f(a_{i(w)})}{|a'_{i(w)}-a_{i(w)}|}\right\}.
\]

Choose a family of vectors $z=(z_w)$ in $\mathbb R^2$, indexed by the nonsmall
vertices $w$, with $z_w$ equal to the determined gradient $G_w$ 
if $\#S_w=3$. To construct an admissible family $P$ from $z$, we define
$G_w:=\Pi_wz_w$ at any nonsmall vertex $w$ with $\#S_w=2$, where
$\Pi_w$ is the orthogonal projection onto $L_w$. Thus, we obtain 
the desired polynomials $P_w$ at all nonsmall vertices $w$ from $z$.
It remains to define $P_u$ at the small vertices $u$. For any vertex $u$,
let $h(u)$ be the first nonsmall vertex on the path from $u$ to the root,
starting at $u$. At a small vertex $u$, we define $G_u:=G_{h(u)}$. Since
$h(u)=h(\pi(u))$ at any small vertex $u$, it follows that $G_u=G_{\pi(u)}$
and hence $P_u$ is admissible in this case.
Using these gradients in \eqref{eq:polynomial}, we obtain the admissible
family $P$ associated with $z$.

For the family $z$ chosen above, we define $\Phi_w(a)$ for any nonsmall
vertex $w$ and any $a\in E$ as follows. If $\#S_w=3$ or $a$ lies on the
line through $a_{i(w)}$ and $a'_{i(w)}$, then we define
$\Phi_w(a):=|f(a)-P_w(a)|$. Otherwise, let $q$ be the gradient of the
affine polynomial agreeing with $f$ at the three noncollinear points
$a_{i(w)}$, $a'_{i(w)}$, and $a$. We define
\begin{equation}\label{eq:three-point-leaf}
 \Phi_w(a):=|(a-a_{i(w)})\cdot n_w|\,|z_w-q|.
\end{equation}
Since $q,G_w\in L_w$, from \eqref{eq:polynomial} and the definition of $q$,
it follows that
\begin{align}
  |f(a)-P_w(a)|&=|(q-G_w)\cdot(a-a_{i(w)})|\notag\\
  &=|q-G_w|\,|(a-a_{i(w)})\cdot n_w|\leq\Phi_w(a),\label{eq:interpolation-error-identity}
\end{align}
where the inequality used $|q-G_w|\leq|z_w-q|$ because $G_w=\Pi_wz_w$.
Using the same projection, we obtain $|z_w-G_w|\leq|z_w-q|$ and hence
$|(a-a_{i(w)})\cdot n_w|\,|z_w-G_w|\leq\Phi_w(a)$ in this case. The same
inequality holds when $\#S_w=3$ or $a$ lies on the line through $a_{i(w)}$
and $a'_{i(w)}$ because its left-hand side is zero.
Define
\begin{align}
  \mathcal F(z;f)
  &:=\sum_{\genfrac{}{}{0pt}{}{(\pi(v),v)\in\mathcal A}{v\text{ nonsmall}}}
    b_vr_{|v|}^{2-p}\left[|z_v-z_{h(\pi(v))}|^p+
    \frac{1}{r_{|h(\pi(v))|}^{p}}\sum_{a\in S_{h(\pi(v))}}\Phi_v(a)^p\right]\notag\\
  &\quad+\sum_{\genfrac{}{}{0pt}{}{(\pi(v),v)\in\mathcal A}{\pi(v)\text{ nonsmall}}}
    b_vr_{|v|}^{2-2p}\Phi_{\pi(v)}(a_{i(v)})^p.\label{eq:edge-scalar}
\end{align}

\emph{Step 2:} We prove that
\begin{equation}\label{eq:scalarized-energy}
  \inf_P\mathcal E(P)\sim\inf_z\mathcal F(z;f),
\end{equation}
where the first infimum is taken over all admissible families for $f$,
the second is taken over all families $z=(z_w)$ indexed by the nonsmall
vertices $w$ as in Step~1, and the implicit positive constants depend
only on $p$.

We first prove $\mathcal E(P)\lesssim\mathcal F(z;f)$ for the family $P$
associated with $z$ in Step~1. By the
estimates following \eqref{eq:three-point-leaf}, we obtain, for any nonsmall
vertex $w$ and any $a\in E$,
\begin{equation}\label{eq:pointwise-errors}
 |f(a)-P_w(a)|\leq\Phi_w(a)
 \ \text{and}\ |(a-a_{i(w)})\cdot n_w|\,|z_w-G_w|\leq\Phi_w(a).
\end{equation}
For any marked edge $(\pi(v),v)$ with $\pi(v)$ small, \eqref{eq:same-cluster}
gives $a_{i(\pi(v))}=a_{i(v)}$. Using this, \eqref{eq:polynomial}, and the
first inequality in \eqref{eq:pointwise-errors}, we obtain
\begin{equation}\label{eq:value-energy-bound}
 \sum_{(\pi(v),v)\in\mathcal A}b_vr_{|v|}^{2-2p}
 |(P_v-P_{\pi(v)})(a_{i(v)})|^p
 \leq\sum_{\genfrac{}{}{0pt}{}{(\pi(v),v)\in\mathcal A}{\pi(v)\text{ nonsmall}}}
 b_vr_{|v|}^{2-2p}\Phi_{\pi(v)}(a_{i(v)})^p.
\end{equation}
Fix a marked edge $(\pi(v),v)$ with $v$ nonsmall. If $\#S_{h(\pi(v))}=3$,
then, applying the affine polynomial estimate in \cite[Lemma~2]{CI} to
$P_v-P_{h(\pi(v))}$ on $B_{i(h(\pi(v)))}$ as in the proof of
Lemma~\ref{lem:local-triangle}, we obtain
\begin{align}
 |G_v-G_{h(\pi(v))}|
 &\lesssim \frac{1}{r_{|h(\pi(v))|}}
 \max_{a\in S_{h(\pi(v))}}|(P_v-P_{h(\pi(v))})(a)|\notag\\
 &\leq \frac{1}{r_{|h(\pi(v))|}}\sum_{a\in S_{h(\pi(v))}}\Phi_v(a),\label{eq:normal-three-point}
\end{align}
where the last inequality used $P_{h(\pi(v))}|_{S_{h(\pi(v))}}=f|_{S_{h(\pi(v))}}$
and the first inequality in \eqref{eq:pointwise-errors}.
If $\#S_{h(\pi(v))}=2$, then, using
$P_{h(\pi(v))}|_{S_{h(\pi(v))}}=f|_{S_{h(\pi(v))}}$,
\eqref{eq:polynomial}, the definition of $t_{h(\pi(v))}$, and the first
inequality in \eqref{eq:pointwise-errors}, we obtain
\begin{align*}
 |t_{h(\pi(v))}\cdot(G_v-G_{h(\pi(v))})|
 &=\frac{|(P_v-P_{h(\pi(v))})(a'_{i(h(\pi(v)))})
          -(P_v-P_{h(\pi(v))})(a_{i(h(\pi(v)))})|}
         {|a'_{i(h(\pi(v)))}-a_{i(h(\pi(v)))}|}\\
 &\leq\frac{\sum_{a\in S_{h(\pi(v))}}\Phi_v(a)}{|a'_{i(h(\pi(v)))}-a_{i(h(\pi(v)))}|}
 \lesssim\frac{1}{r_{|h(\pi(v))|}}\sum_{a\in S_{h(\pi(v))}}\Phi_v(a).
\end{align*}
Since $G_{h(\pi(v))}-z_{h(\pi(v))}$ is parallel to $t_{h(\pi(v))}$ in this case,
from the second inequality in \eqref{eq:pointwise-errors} with $w=v$,
it follows that
\begin{align}
 |n_{h(\pi(v))}\cdot(G_v-G_{h(\pi(v))})|
 &\leq |z_v-z_{h(\pi(v))}|+|n_{h(\pi(v))}\cdot(G_v-z_v)|\notag\\
 &=|z_v-z_{h(\pi(v))}|+
 \frac{|(a'_{i(h(\pi(v)))}-a_{i(h(\pi(v)))})\cdot n_v|\,|G_v-z_v|}
 {|a'_{i(h(\pi(v)))}-a_{i(h(\pi(v)))}|}\notag\\
 &\leq |z_v-z_{h(\pi(v))}|+
 \frac{\sum_{a\in S_{h(\pi(v))}}\Phi_v(a)}{|a'_{i(h(\pi(v)))}-a_{i(h(\pi(v)))}|},\label{eq:normal-two-point}
\end{align}
where the equality used that $G_v-z_v$ is parallel to $t_v$ and
$|n_{h(\pi(v))}\cdot t_v|=|t_{h(\pi(v))}\cdot n_v|$ if $\#S_v=2$ and that
$G_v=z_v$ if $\#S_v=3$, and where the last step used the triangle inequality.
Using \eqref{eq:normal-three-point}--\eqref{eq:normal-two-point},
$|a'_{i(h(\pi(v)))}-a_{i(h(\pi(v)))}|\geq\varepsilon r_{|h(\pi(v))|}$,
and $G_{\pi(v)}=G_{h(\pi(v))}$, we obtain
\begin{equation}\label{eq:edge-gradient-bound}
 |G_v-G_{\pi(v)}|\lesssim |z_v-z_{h(\pi(v))}|
 +\frac{1}{r_{|h(\pi(v))|}}\sum_{a\in S_{h(\pi(v))}}\Phi_v(a).
\end{equation}
By the admissibility, $G_v=G_{\pi(v)}$ if $v$ is small. Using
\eqref{eq:value-energy-bound} and \eqref{eq:edge-gradient-bound}, we
obtain
\begin{equation}\label{eq:jet-by-scalarized-energy}
 \mathcal E(P)\lesssim\mathcal F(z;f).
\end{equation}

Conversely, for any admissible family $P$, we choose $z_w=G_w$ at the
nonsmall vertices and prove $\mathcal F(z;f)\lesssim\mathcal E(P)$.
Fix a marked edge $(\pi(v),v)$ with $v$ nonsmall.
For any $a\in S_{h(\pi(v))}$, using $P_{h(\pi(v))}(a)=f(a)$ and the affine form of
$P_{h(\pi(v))}-P_v$, we obtain
\[
 f(a)-P_v(a)=(P_{h(\pi(v))}-P_v)(a_{i(v)})
                 +(G_{h(\pi(v))}-G_v)\cdot(a-a_{i(v)}).
\]
By the definition of $\Phi_w$, the choice $z_w=G_w$, and
\eqref{eq:interpolation-error-identity}, we obtain, for any nonsmall
vertex $w$ and any $a\in E$,
\begin{equation}\label{eq:phi-exact-error}
 \Phi_w(a)=|f(a)-P_w(a)|.
\end{equation}
Using this,
$S_{h(\pi(v))}\subset B_{i(h(\pi(v)))}$, $B_{i(v)}\subset B_{i(h(\pi(v)))}$, and
$\#S_{h(\pi(v))}\leq3$, we obtain
\begin{equation}\label{eq:reverse-edge-bound}
 \frac{1}{r_{|h(\pi(v))|}^p}\sum_{a\in S_{h(\pi(v))}}\Phi_v(a)^p
 \lesssim |G_v-G_{\pi(v)}|^p+
 \frac{|(P_v-P_{h(\pi(v))})(a_{i(v)})|^p}{r_{|h(\pi(v))|}^p}.
\end{equation}
To sum the last term of \eqref{eq:reverse-edge-bound} over the marked
edges, we use the estimate
\begin{equation}\label{eq:descendant-sum}
 \sum_{\genfrac{}{}{0pt}{}{(\pi(v),v)\in\mathcal A,\,j\in[h(\pi(v)),v]}{|v|=|j|+\ell}}
 b_v\lesssim b_j
\end{equation}
for any vertex $j$ and any integer $\ell\geq0$, where the implicit
positive constant is independent of $E$, $j$, and $\ell$.
Indeed, if $\ell=0$, then only $v=j$ can contribute. For $\ell\geq1$ and
any term in the sum, let $w$ be the child of $j$ on $[j,v]$. Since the
vertices in $[w,v]\setminus\{v\}$ are small, from \eqref{eq:same-cluster}
it follows that $E_{i(v)}=E_{i(w)}$ and hence
\[
 z_{i(v)}\in r_{|v|}\mathbb Z^2\cap\bigcup_{\pi(w)=j} B(a_{i(w)},Kr_{|v|}).
\]
Using the bound on the number of children following \eqref{eq:adjacent-centers},
we obtain a uniform bound on the number of possible indices $i(v)\in I_{|j|+\ell}$.
Applying Lemma~\ref{lem:product-weights}\textup{(iii)} with $u=j$ to these
indices, we obtain \eqref{eq:descendant-sum}.
For a term involving $P_{h(\pi(v))}$ in \eqref{eq:reverse-edge-bound}, let
$w$ be the child of $h(\pi(v))$ on $[h(\pi(v)),v]$. Note that
$a_{i(v)}=a_{i(w)}$ and hence $P_v(a_{i(v)})=P_w(a_{i(w)})$. Using \eqref{eq:descendant-sum} with $j=w$, we obtain
\begin{equation}\label{eq:reverse-group-bound}
 \sum_{\genfrac{}{}{0pt}{}{(\pi(v),v)\in\mathcal A}
                          {h(\pi(v))=\pi(w),\,w\in[h(\pi(v)),v]}}
  b_vr_{|v|}^{2-p}
  \frac{|(P_v-P_{\pi(w)})(a_{i(v)})|^p}{r_{|\pi(w)|}^p}
 \lesssim b_wr_{|w|}^{2-2p}|(P_w-P_{\pi(w)})(a_{i(w)})|^p ,
\end{equation}
where we used $\sum_{\ell\geq0}16^{-\ell(2-p)}<\infty$, and the
implicit positive constant depends only on $p$.
Using the admissibility, \eqref{eq:same-cluster}, \eqref{eq:polynomial}, and
\eqref{eq:phi-exact-error}, we obtain
\begin{align*}
 0\leq\mathcal F(z;f)-\mathcal E(P)
 =\sum_{\genfrac{}{}{0pt}{}{(\pi(v),v)\in\mathcal A}{v\text{ nonsmall}}}
   \frac{b_vr_{|v|}^{2-p}}{r_{|h(\pi(v))|}^{p}}
   \sum_{a\in S_{h(\pi(v))}}\Phi_v(a)^p\lesssim\mathcal E(P),
\end{align*}
where the inequality used \eqref{eq:reverse-edge-bound} and
\eqref{eq:reverse-group-bound} summed over $w$ with $(\pi(w),w)\in\mathcal A$.
Taking infima in this estimate and \eqref{eq:jet-by-scalarized-energy}
gives \eqref{eq:scalarized-energy}.

\emph{Step 3:} We construct a new weighted graph by considering the following
two cases for any nonsmall $w\in\mathcal T$. Any $w\in\mathcal T$ is
included at most once.
\begin{enumerate}
\item[\textup{(i)}] If $\#S_w=2$, then we include $w$ in the graph. If
$w\ne\emptyset$, then $(\pi(w),w)\in\mathcal A$ because $w$ is flat.
For this marked edge, if $\#S_{h(\pi(w))}=2$, then we include $h(\pi(w))$
in the graph and add the edge $(h(\pi(w)),w)$. If $\#S_{h(\pi(w))}=3$,
then we add a new leaf and join it to $w$.

For any summand of the inner sum in the first sum of \eqref{eq:edge-scalar}
with $v=w$, if the value of $\Phi_v$ is given by \eqref{eq:three-point-leaf},
then we add a new leaf and join it to $v$. For any summand of the second sum
of \eqref{eq:edge-scalar} with $\pi(v)=w$, if the value of $\Phi_{\pi(v)}$ is
given by \eqref{eq:three-point-leaf}, then we add a new leaf and join it to
$\pi(v)$.
\item[\textup{(ii)}] If $\#S_w=3$, $w\ne\emptyset$, and $\#S_{h(\pi(w))}=2$,
then $\pi(w)$ is either small or equal to the flat vertex $h(\pi(w))$,
which implies that $(\pi(w),w)\in\mathcal A$. For this marked edge, we include
$h(\pi(w))$ in the graph and join it to a new leaf.
\end{enumerate}
Figure~\ref{fig:weighted-graph} illustrates the above construction.
\begin{figure}[H]
 \centering
 \includegraphics{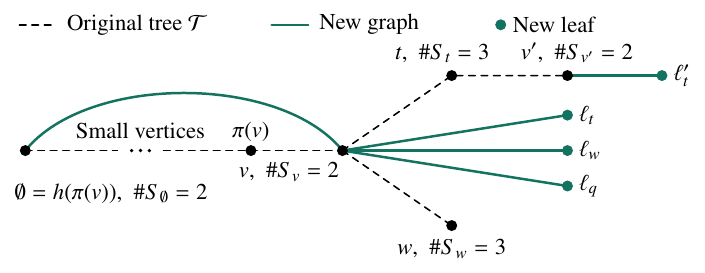}
 \caption{A portion of $\mathcal T$ and two disjoint trees in the new graph.
 The distinct leaves $\ell_t$ and $\ell'_t$ both have value $z_t$.
 The leaf $\ell_w$ corresponds to $w$, and $\ell_q$ is added for a term
 involving $\Phi_v$ as in \eqref{eq:three-point-leaf}.}
 \label{fig:weighted-graph}
\end{figure}

For any edge $e$ of the new graph, the term in \eqref{eq:edge-scalar} used
to add $e$ has the form $c|z_v-z_{h(\pi(v))}|^p$, $c|z_v-q|^p$, or
$c|z_{\pi(v)}-q|^p$, using \eqref{eq:three-point-leaf} in the last two cases.
In each case, we define $c_e:=c$. It is easy to verify that the graph is a
disjoint union of trees (called the \emph{forest}) and that the forest and its edge weights depend
only on $E$ and $p$.

Let $L$ be the set of new leaves. For any $\ell\in L$, define
\[
 g(\ell):=
 \begin{cases}
  z_{h(\pi(w))} & \text{if $\ell$ was added in (i) when $\#S_{h(\pi(w))}=3$},\\
  z_w & \text{if $\ell$ was added in (ii)},\\
  q & \text{if $\ell$ was added for $\Phi_w$ defined by \eqref{eq:three-point-leaf}}.
 \end{cases}
\]
In any of these cases, $g(\ell)$ is the gradient of the unique affine
polynomial agreeing with $f$ at three fixed noncollinear points of $E$
and hence is linear in $f$. For any vector-valued function $U$ on the
forest with $U|_L=g$, we take $z_w=U(w)$ at the nonsmall vertices $w$
with $\#S_w=2$. By the construction of the forest and the definition of $g$,
we obtain
\begin{equation}\label{eq:graph-energy}
 \mathcal F(z;f)=R(f)+\sum_e c_e|\Delta_e U|^p,
\end{equation}
where the sum is taken over the edges of the graph and $R(f)\geq0$ is
the sum of the terms in \eqref{eq:edge-scalar} independent of $z$.

In a tree with at least two leaves in $L$, we retain the minimal subtree
containing these leaves. The leaf set of the retained subtree consists
exactly of the leaves of the given tree that belong to $L$. On the retained
subtree, we define $U:=(Tg_1,Tg_2)$, where $T$ is the scalar extension
operator from Theorem~\ref{lem:scalar} and $g_1$ and $g_2$ are the
coordinates of $g$ on its leaves. On any omitted branch, we extend $U$
by its value at the unique vertex where the branch meets the retained
subtree. On a tree with just one leaf $\ell$ in $L$, we take
$U\equiv g(\ell)$, and on a tree with no leaf in $L$, we take $U\equiv\mathbf{0}$.
By \eqref{eq:graph-energy} and $R(f)\geq0$, we obtain
\begin{equation}\label{eq:scalarized-near-minimum}
 \mathcal F(z;f)\lesssim R(f)+\inf_{\widetilde U|_L=g}\sum_e c_e|\Delta_e\widetilde U|^p
 =\inf_{\widetilde z}\mathcal F(\widetilde z;f),
\end{equation}
where the inequality used \eqref{eq:scalar-energy} for the two coordinates
of $U$ and the
constant extension along the omitted branches, and the equality
used \eqref{eq:graph-energy} with $\widetilde z_w=\widetilde U(w)$.
Here the first infimum is taken over all vector-valued functions
$\widetilde U$ on the forest with $\widetilde U|_L=g$, the second is
taken over the same families as the infimum over $z$ in
\eqref{eq:scalarized-energy}, and the implicit positive constant depends
only on $p$.

Let $\mathcal P f:=(P_v)_{v\in\mathcal T}$, where $P$ is the
admissible family constructed in Step~1 with $z_w=U(w)$ at any nonsmall
vertex $w$ satisfying $\#S_w=2$. By the above construction, we find that
$\mathcal P$ is linear.
Using \eqref{eq:jet-by-scalarized-energy}, \eqref{eq:scalarized-near-minimum},
and \eqref{eq:scalarized-energy}, we obtain
\[
 \mathcal E(\mathcal P f)\lesssim\mathcal F(z;f)
 \lesssim\inf_{\widetilde z}\mathcal F(\widetilde z;f)
 \sim\inf_{\widetilde P}\mathcal E(\widetilde P).
\]
This proves \textup{(i)}.

We now prove \textup{(ii)}. Let $\Lambda$ be the set of linear functionals
$f\mapsto g_j(\ell)$ for $j\in\{1,2\}$ and leaves $\ell$ of the retained
subtrees. By the definition of $g$, these functionals have depth at most
three. Applying Proposition~\ref{lem:tree-pairs} to the two coordinates
of $g$ on the leaves of any retained subtree and using
\eqref{eq:scalarized-energy} and the equality in
\eqref{eq:scalarized-near-minimum}, we obtain weights $w_{ab}\geq0$ such that
\[
 \inf_{\widetilde P}\mathcal E(\widetilde P)
 \sim R(f)+\sum_{\{a,b\}\subset\Lambda}w_{ab}|a(f)-b(f)|^p.
\]
For the terms in $R(f)$ involving vector differences, we take
$\xi(f):=(z_v)_j-(z_{h(\pi(v))})_j$ for $j\in\{1,2\}$. For the terms
involving $\Phi_w(x)=|f(x)-P_w(x)|$, we take $\xi(f):=f(x)-P_w(x)$.
By Step~1, the two types of functionals have depth at most six and four,
respectively. Let $\xi_1,\ldots,\xi_{k_0}$ be the distinct functionals
obtained above. For any $\nu\in\{1,\ldots,k_0\}$, we add the coefficients
$c$ of the terms $c|\xi_\nu(f)|^p$ in the expansion of $R(f)$ from
\eqref{eq:edge-scalar}. We take $\eta_\nu:=(\sum c)^{\frac{1}{p}}\xi_\nu$.
Thus, $R(f)\sim\sum_{\nu=1}^{k_0}|\eta_\nu(f)|^p$, which gives
\eqref{eq:marked-pairs}.

It remains to bound $\#\Lambda+k_0$. In \eqref{eq:edge-scalar}, a fixed
pair of spatial indices $(i(h(\pi(v))),i(v))$ in the first sum determines at
most $2(1+\#S_{h(\pi(v))})\leq8$ linear functionals, and a fixed pair
$(i(\pi(v)),i(v))$ in the second determines at most two. We count these
pairs by fixing their first index.

In the first sum, let $s$ be the spatial index of the child of
$h(\pi(v))$ on $[h(\pi(v)),v]$.
The vertices strictly between $h(\pi(v))$ and $v$ are small. By
\eqref{eq:same-cluster}, we obtain $E_{i(w)}=E_s$ for any vertex $w$ on
the path from the child with spatial index $s$ to $v$. In particular,
the distance $|a_{i(w)}'-a_{i(w)}|$ equals $|a_s'-a_s|$ along this path.
Since $v$ is nonsmall, from Definition~\ref{def:spatial-index-cases},
it follows that
\[
 |v|=\min\{k\in\{|h(\pi(v))|+1,\ldots,J\}:\varepsilon r_k\leq|a_s'-a_s|\}.
\]
Thus, the number of possible $i(v)$ for fixed $s$ is uniformly bounded.
By \eqref{eq:adjacent-centers}, the numbers of possible $s$ (resp $i(v)$)
for fixed $i(h(\pi(v)))$ (resp $i(\pi(v))$) are also uniformly bounded.
These, together with \eqref{eq:trace-index-count}, further imply
$\#\Lambda+k_0\lesssim\#E$,
where the implicit positive constant is independent of $E$ and $p$.
This completes the proof of Lemma~\ref{lem:selection}.
\end{proof}

\begin{proposition}\label{prop:energy-bound}
Let $p\in(1,2)$, and let $E\subset\mathbb R^2$ be finite with $\#E\geq2$.
For any $f:E\to\mathbb R$ and any extension $F\in\dot W^{2,p}(\mathbb R^2)$ of $f$,
\begin{equation}\label{eq:energy-bound}
 \mathcal E(\mathcal P f)\lesssim\|D^2F\|_{L^p(\mathbb R^2)}^p,
\end{equation}
where $\mathcal P$ is as in Lemma~\ref{lem:selection}\textup{(i)} and
the implicit positive constant depends only on $p$.
\end{proposition}

\begin{proof}
Fix $f:E\to\mathbb R$ and an extension $F\in\dot W^{2,p}(\mathbb R^2)$ of $f$.
At any nonsmall vertex $v$ with $\#S_v=2$, we define
$\widetilde G_v:=\Pi_v((\nabla F)_{B_{i(v)}})$. At the other vertices,
we use the gradients specified in Step~1 of the proof of
Lemma~\ref{lem:selection}. Then \eqref{eq:polynomial} defines an
admissible family $\widetilde P$. For any active spatial index $i$, let
$A_i:=\fint_{B_i}|D^2F|$.

Applying the $L^1$ Poincar\'e inequality on $B_{i(u)}$ and using
$B_{i(v)}\subset B_{i(u)}$ and $r_{|u|}=16r_{|v|}$ for $u=\pi(v)$, we obtain
\begin{equation}\label{eq:means}
 |(\nabla F)_{B_{i(v)}}-(\nabla F)_{B_{i(u)}}|
 \leq\fint_{B_{i(v)}}|\nabla F-(\nabla F)_{B_{i(u)}}|
 \lesssim r_{|u|} A_{i(u)} .
\end{equation}
For $q\in(1,\infty)$, $\lambda\in(0,\infty)$, and $g\in L^q(\mathbb R^2)$,
by Lemma~\ref{lem:balls}, we obtain
$|\fint_{B(z_i,\lambda r_k)}g|\lesssim\mathcal M g(x)$ for any
$k\in\{0,\ldots,J\}$, $i\in\mathcal I\cap I_k$, and $x\in V_i$, where
$\mathcal M$ denotes the uncentered Hardy--Littlewood maximal operator
on $\mathbb R^2$. Using
$|V_i|\sim r_k^2$, $\sum_{i\in\mathcal I}\mathbf 1_{V_i}\lesssim1$,
and the $L^q$ boundedness of $\mathcal M$, we obtain
\begin{equation}\label{eq:spatial-embedding}
 \left[\sum_{k=0}^J r_k^2\sum_{i\in\mathcal I\cap I_k}
 \left|\fint_{B(z_i,\lambda r_k)}g\right|^q\right]^{\frac{1}{q}}
 \lesssim\left[\sum_{i\in\mathcal I}\int_{V_i}(\mathcal M g)^q\right]^{\frac{1}{q}}
 \lesssim\|g\|_{L^q(\mathbb R^2)},
\end{equation}
where the implicit positive constant depends only on $q$ and $\lambda$.
From \eqref{eq:spatial-embedding} with $q=p$, $\lambda=K$, and
$g=|D^2F|$, we deduce that
\begin{equation}\label{eq:spatial-sum}
 \sum_{k=0}^J r_k^2\sum_{i\in\mathcal I\cap I_k}A_i^p
 \lesssim\|D^2F\|_{L^p(\mathbb R^2)}^p .
\end{equation}

For a vertex $v$ whose index satisfies
Definition~\ref{def:spatial-index-cases}\textup{(\ref*{case:secant})},
the projection gives
\begin{equation}\label{eq:projected-gradient}
 |\widetilde G_v-(\nabla F)_{B_{i(v)}}|
 \leq\frac{2}{|a_{i(v)}'-a_{i(v)}|}\|F-L_{B_{i(v)},F}\|_{L^\infty(B_{i(v)})},
\end{equation}
where $L_{B_{i(v)},F}$ is as in \eqref{eq:local-affine}.
For any nonsmall vertex $v$, we prove that
\begin{equation}\label{eq:nonsmall-approx}
 \|F-\widetilde P_v\|_{L^\infty(B_{i(v)})}
 +r_{|v|}|\widetilde G_v-(\nabla F)_{B_{i(v)}}|
 \lesssim r_{|v|}^2 A_{i(v)}.
\end{equation}
Indeed, if $i(v)$ satisfies
Definition~\ref{def:spatial-index-cases}\textup{(\ref*{case:secant})}, then
\eqref{eq:projected-gradient} and $|a_{i(v)}'-a_{i(v)}|\geq\varepsilon r_{|v|}$ give
$r_{|v|}|\widetilde G_v-(\nabla F)_{B_{i(v)}}|\lesssim
\|F-L_{B_{i(v)},F}\|_{L^\infty(B_{i(v)})}$.
Since $\widetilde P_v-L_{B_{i(v)},F}$ is affine and
$\widetilde P_v(a_{i(v)})=F(a_{i(v)})$, it follows that
\[
 \|F-\widetilde P_v\|_{L^\infty(B_{i(v)})}
 \lesssim \|F-L_{B_{i(v)},F}\|_{L^\infty(B_{i(v)})}
 +r_{|v|}|\widetilde G_v-(\nabla F)_{B_{i(v)}}|
 \lesssim \|F-L_{B_{i(v)},F}\|_{L^\infty(B_{i(v)})}.
\]
Using these estimates and \eqref{eq:local-poincare}, we obtain
\eqref{eq:nonsmall-approx}. If $i(v)$ satisfies
Definition~\ref{def:spatial-index-cases}\textup{(\ref*{case:triangle})},
then \eqref{eq:local-poincare} and \eqref{eq:triangle-affine-approx} with
$B=B_{i(v)}$ give \eqref{eq:nonsmall-approx}.
Next, we prove that, for any $(\pi(v),v)\in\mathcal A$, the following estimate holds
\begin{equation}\label{eq:path-increments}
 |\widetilde G_v-\widetilde G_{\pi(v)}|+
 r_{|v|}^{-1}|(\widetilde P_v-\widetilde P_{\pi(v)})(a_{i(v)})|
 \lesssim\sum_{w\in[h(\pi(v)),v]}r_{|w|} A_{i(w)} .
\end{equation}
Indeed, the admissibility of $\widetilde P$ gives
$\widetilde G_{\pi(v)}=\widetilde G_{h(\pi(v))}$. If $v$ is nonsmall, then
\begin{align*}
 |\widetilde G_v-\widetilde G_{\pi(v)}|
 &\leq |\widetilde G_v-(\nabla F)_{B_{i(v)}}|
       +|\widetilde G_{h(\pi(v))}-(\nabla F)_{B_{i(h(\pi(v)))}}|\\
 &\quad+\sum_{w\in[h(\pi(v)),v]\setminus\{h(\pi(v))\}}
       |(\nabla F)_{B_{i(w)}}-(\nabla F)_{B_{i(\pi(w))}}|\\
 &\lesssim r_{|v|}A_{i(v)}+r_{|h(\pi(v))|}A_{i(h(\pi(v)))}
       +\sum_{w\in[h(\pi(v)),v]\setminus\{v\}}r_{|w|}A_{i(w)}\\
 &\lesssim\sum_{w\in[h(\pi(v)),v]}r_{|w|}A_{i(w)},
\end{align*}
where the second inequality used \eqref{eq:nonsmall-approx} at the
nonsmall vertices $v$ and $h(\pi(v))$ and \eqref{eq:means} along $[h(\pi(v)),v]$.
If $v$ is small, then $\widetilde G_v=\widetilde G_{\pi(v)}$ by the admissibility
of $\widetilde P$. Then we estimate the second
term of \eqref{eq:path-increments}.
If $\pi(v)$ is nonsmall, then $h(\pi(v))=\pi(v)$. Using \eqref{eq:polynomial}, $F|_E=f$,
$a_{i(v)}\in B_{i(\pi(v))}$, and $r_{|\pi(v)|}=16r_{|v|}$, we obtain
\[
 r_{|v|}^{-1}|(\widetilde P_v-\widetilde P_{\pi(v)})(a_{i(v)})|
 \leq 16r_{|\pi(v)|}^{-1}\|F-\widetilde P_{\pi(v)}\|_{L^\infty(B_{i(\pi(v))})}
 \lesssim r_{|\pi(v)|}A_{i(\pi(v))},
\]
where the last inequality used \eqref{eq:nonsmall-approx}. If $\pi(v)$ is
small, then \eqref{eq:same-cluster} and \eqref{eq:polynomial} give
$(\widetilde P_v-\widetilde P_{\pi(v)})(a_{i(v)})=0$.
This proves \eqref{eq:path-increments}.
For $(\pi(v),v)\in\mathcal A$, the spatial indices on $[h(\pi(v)),v]$
belong to $\mathcal I$ because this path consists of marked edges.
Using \eqref{eq:jet-energy}, \eqref{eq:path-increments}, and
$r_{|v|}=16^{-(|v|-|w|)}r_{|w|}$, we obtain
\begin{align*}
 \mathcal E(\widetilde P)
 &\lesssim\sum_{(\pi(v),v)\in\mathcal A}b_v
   \left[\sum_{w\in[h(\pi(v)),v]}16^{-(|v|-|w|)\frac{2-p}{p}}
                r_{|w|}^{\frac{2}{p}}A_{i(w)}\right]^p\\
 &\lesssim\sum_{\ell\geq0}16^{-\ell\frac{2-p}{p}}
       \sum_{w:\,i(w)\in\mathcal I}r_{|w|}^2A_{i(w)}^p
       \sum_{\genfrac{}{}{0pt}{}{(\pi(v),v)\in\mathcal A,\,w\in[h(\pi(v)),v]}{|v|=|w|+\ell}}b_v\\
 &\lesssim\sum_{w:\,i(w)\in\mathcal I}b_wr_{|w|}^2A_{i(w)}^p
 =\sum_{k=0}^J r_k^2\sum_{i\in\mathcal I\cap I_k}A_i^p ,
\end{align*}
where the second inequality used H\"older's inequality, the third
inequality used \eqref{eq:descendant-sum} and $p\in(1,2)$,
and the equality used Lemma~\ref{lem:product-weights}\textup{(ii)}.
From \eqref{eq:spatial-sum} and Lemma~\ref{lem:selection}\textup{(i)},
we deduce that
\[
 \mathcal E(\mathcal P f)\lesssim\mathcal E(\widetilde P)
 \lesssim\|D^2F\|_{L^p(\mathbb R^2)}^p.
\]
This completes the proof of Proposition~\ref{prop:energy-bound}.
\end{proof}

\section{Proofs of the Main Theorems}
\label{sec:synthesis}

In this section, we prove the main theorems. We combine the local affine
polynomials into an extension and estimate its Hessian in
Subsection~\ref{sec:synthesis-localization}. Subsection~\ref{sec:extension-proof}
gives the finite-set results and a lower bound for the depth of extension
operators. In Subsection~\ref{sec:trace-counterexamples}, we present
counterexamples for trace formulas and extension estimates.
Subsection~\ref{sec:infinite-sets} completes the proof of
Theorem~\ref{thm:main} for infinite sets.

\subsection{Extension by Local Affine Polynomials}
\label{sec:synthesis-localization}

In this subsection, we construct the extension from the local affine
polynomials and estimate its Hessian.

Let $E\subset\mathbb R^2$ be finite with $\#E\geq2$. Recall from
Section~\ref{sec:partitions} that $r_k=16^{-k}\diam E$ for
$k\in\mathbb Z$. For $k\in\{1,\ldots,J\}$, let
$\chi_k:\mathbb R^2\to[0,1]$ be a smooth function such that
$\chi_k(x)=1$ for $\dist(x,E)\leq r_k$,
$\supp\chi_k\subset\{x:\dist(x,E)<3r_k\}$, and
$|D^s\chi_k|\lesssim r_k^{-s}$ for $s\in\{1,2\}$. Such a function is given by
$\mathbf 1_{\{x:\dist(x,E)<2r_k\}}*r_k^{-2}\rho(\frac{\cdot}{r_k})$,
where $\rho$ is a fixed smooth probability density supported in
$B(\mathbf{0},\frac{1}{4})$. For an admissible family $P$ as in
Definition~\ref{def:admissible-family}, we define
\begin{equation}\label{eq:synthesis}
 S(P):=P_{\emptyset}+\sum_{k=1}^J\chi_k
               \sum_{|v|=k}m_v(P_v-P_{\pi(v)}),
\end{equation}
where $m_v$ is as in \eqref{eq:mass-function}.
Clearly, the function $S(P)$ is smooth and $S(P)=P_{\emptyset}$ on
$\{x:\dist(x,E)\geq3r_1\}$.

To verify that $S(P)|_E=f$, we use the following identity. For any
$k\in\{1,\ldots,J\}$, any vertex $u$ with $|u|=k-1$, and any
$x\in\mathbb R^2$ with $\dist(x,E)\leq3r_k$,
\begin{equation}\label{eq:local-marginal}
 \sum_{v:\,\pi(v)=u}m_v(x)=m_u(x).
\end{equation}
Indeed, by \eqref{eq:psi}, $\psi_j(x)\ne0$ implies
$\dist(z_j,E)\leq |z_j-x|+\dist(x,E)\leq7r_k$ for any $j\in I_k$,
and hence $j$ is active. Using this, \eqref{eq:mass-function}, and
\eqref{eq:refinement}, we obtain \eqref{eq:local-marginal}.
Since $\chi_k|_E=1$ for any $k$, from \eqref{eq:local-marginal}
it follows that
\[
 S(P)|_E=\sum_{|v|=J}(m_vP_v)|_E\ \text{and}\
 \sum_{|v|=J}m_v|_E=\sum_{|v|=J-1}m_v|_E=\cdots=m_{\emptyset}=1 .
\]
For $x\in E$ and $|v|=J$, \eqref{eq:psi} and \eqref{eq:J} imply
that $m_v(x)\ne0$ only if $x\in E_{i(v)}=\{a_{i(v)}\}$. Since
$P_v(a_{i(v)})=f(a_{i(v)})$, it follows that $S(P)|_E=f$.

\begin{lemma}\label{lem:trace-localization}
Let $p\in(1,2)$, and let $E\subset\mathbb R^2$ be finite with $\#E\geq2$.
There exist at most $C\#E$ linear functionals $\lambda_\nu$ of depth
at most six such that, for any $f:E\to\mathbb R$ and any admissible family
$P$ for $f$,
\begin{equation}\label{eq:synthesis-bound}
 \|D^2S(P)\|_{L^p(\mathbb R^2)}^p
 \lesssim \mathcal E(P)+\sum_\nu|\lambda_\nu(f)|^p
\end{equation}
and
\begin{equation}\label{eq:trace-localization}
 \|f\|_{\dot W^{2,p}(E)}^p
 \sim \inf_{\widetilde P}\mathcal E(\widetilde P)
                  +\sum_\nu|\lambda_\nu(f)|^p ,
\end{equation}
where the infimum is taken over all admissible families $\widetilde{P}$ for $f$.
Here the constant $C$ is absolute and the implicit positive constants
depend only on $p$.
\end{lemma}

\begin{proof}
Fix $f:E\to\mathbb R$.
We prove the lemma in the following three steps.

\emph{Step 1:} We construct $\lambda_\nu$ and prove the lower bound
in \eqref{eq:trace-localization}. We use the spatial indices and balls
$B_i$ from Section~\ref{sec:partitions}. For $i$ satisfying
Definition~\ref{def:spatial-index-cases}\textup{(\ref*{case:triangle})},
let $P_i$ be as in Lemma~\ref{lem:local-triangle}, with $F(a)$ replaced by
$f(a)$ for $a\in\{a_i,a_i',a_i''\}$.

For $k\in\{1,\ldots,J\}$, let $\mathcal Q_k$ be a fixed partition of $\mathbb R^2$
into half-open grid squares of side $r_k$. For $Q\in\mathcal Q_k$ with
center $x_Q$, we define
\[
 \mathcal I(k,Q):=\{i\in I_{k-1}\cup I_k:
                i\text{ is active}\ \text{and}\ |z_i-x_Q|\leq180r_{k-1}\}.
\]
We define
\[
 d_{k,Q}^{\,p}:=\sum_{\{i,j\}\subset\mathcal I(k,Q)}
 \left[
   r_k^{-2p}|(P_i-P_j)(x_Q)|^p
   +r_k^{-p}\sum_{m=1}^2|\partial_m(P_i-P_j)|^p
 \right],
\]
where the sum is taken over all unordered pairs of distinct indices
that both satisfy Definition~\ref{def:spatial-index-cases}\textup{(\ref*{case:triangle})}.
Let
\[
 \Omega_k:=\left\{x\in\mathbb R^2:\frac{r_{k+1}}{2}\leq\max\{\dist(x,E),r_J\}\leq3r_k\right\}.
\]
For any pair $\{i,j\}$ in the sum defining $d_{k,Q}$, we fix an order of
its indices. We consider the three maps $f\mapsto r_k^{-2}(P_i-P_j)(x_Q)$
and $f\mapsto r_k^{-1}\partial_m(P_i-P_j)$ for $m\in\{1,2\}$. We obtain
the corresponding functionals $\lambda_\nu$ by multiplying these maps by
$(|Q\cap\Omega_k|+r_k^2\mathbf 1_{\{\mathcal I(k,Q)\text{ contains a flat index}\}})^{\frac{1}{p}}$
for any $Q\in\mathcal Q_k$.
By the definition of $d_{k,Q}$, we obtain
\begin{equation}\label{eq:local-functional-sum}
 \sum_\nu|\lambda_\nu(f)|^p
 =\sum_{k,Q}|Q\cap\Omega_k|d_{k,Q}^{\,p}
 +\sum_{\genfrac{}{}{0pt}{}{(k,Q)}{\mathcal I(k,Q)\text{ contains a flat index}}}
   r_k^2d_{k,Q}^{\,p}.
\end{equation}
Each $\lambda_\nu$ depends only on the values of $f$ on
$\{a_i,a_i',a_i''\}\cup\{a_j,a_j',a_j''\}$ for its corresponding pair
$\{i,j\}$ and hence has depth at most six. Note that
$\#\mathcal I(k,Q)\lesssim1$ and that, for any fixed spatial index $i$,
$\#\{(k,Q):i\in\mathcal I(k,Q)\}\lesssim1$. From these
bounds and \eqref{eq:trace-index-count}, we deduce that there exist at
most $C\#E$ linear functionals $\lambda_\nu$ with an absolute constant $C$.

Fix an extension $F\in\dot W^{2,p}(\mathbb R^2)$ of $f$. For any $Q\in\mathcal Q_k$,
let $B$ be a ball centered at $x_Q$ containing $Q$ and all $B_i$ with $i\in\mathcal I(k,Q)$,
with radius a fixed absolute multiple of $r_k$. Using
Lemma~\ref{lem:local-triangle} for $P_i$ and $P_j$ on $B$ and
$\#\mathcal I(k,Q)\lesssim1$, we obtain $d_{k,Q}\lesssim\fint_B|D^2F|$.
In particular, $d_{k,Q}\lesssim\mathcal M(|D^2F|)$ on $Q$.
If $\mathcal I(k,Q)$ contains a flat index, then we select one such index
$j\in I_\ell$ with $\ell\in\{k-1,k\}$. By Lemma~\ref{lem:product-weights}\textup{(ii)}
and the definition of marked edges, we find that $j\in\mathcal I$,
where $\mathcal I$ is as defined immediately before Lemma~\ref{lem:balls}.
Using \eqref{eq:local-functional-sum}, we obtain
\begin{align*}
 \sum_\nu|\lambda_\nu(f)|^p
 &\lesssim\sum_{k=1}^J\int_{\Omega_k}[\mathcal M(|D^2F|)]^p
   +\sum_{\ell=0}^J r_\ell^2\sum_{j\in\mathcal I\cap I_\ell}
       \left[\fint_{B(z_j,\lambda r_\ell)}|D^2F|\right]^p\\
 &\lesssim \|\mathcal M(|D^2F|)\|_{L^p(\mathbb R^2)}^p
   +\|D^2F\|_{L^p(\mathbb R^2)}^p
 \lesssim \|D^2F\|_{L^p(\mathbb R^2)}^p,
\end{align*}
where the first inequality used $B\subset B(z_j,\lambda r_\ell)$ for a
fixed absolute $\lambda$ and $\#\{(k,Q):j\in\mathcal I(k,Q)\}\lesssim1$, and
the second used $\sum_{k=1}^J\mathbf 1_{\Omega_k}\lesssim1$ and
\eqref{eq:spatial-embedding} with $q=p$.
From this and Proposition~\ref{prop:energy-bound}, we deduce
the lower bound in \eqref{eq:trace-localization} by taking the infimum
over extensions $F$ of $f$.

\emph{Step 2:} We prove \eqref{eq:synthesis-bound} for the sum over the
marked edges in $S(P)$.
Fix an admissible family $P$ for $f$.
For a smooth function $\eta$, an affine polynomial $L$, and $r\in(0,\infty)$,
by the product rule and the affine form of $L$, we obtain, for any
$x,x_0\in\mathbb R^2$ with $|x-x_0|\leq(K+4)r$,
\begin{equation}\label{eq:error-derivative}
 |D^2(\eta L)(x)|\lesssim
 [r^2|D^2\eta(x)|+r|\nabla\eta(x)|]
 \left[\frac{|L(x_0)|}{r^2}+\frac{|\nabla L|}{r}\right].
\end{equation}
By the derivative bounds for $\chi_k$ and
Lemma~\ref{lem:product-weights}\textup{(i)}, we obtain, for any
$k\in\{1,\ldots,J\}$, $v$ with $|v|=k$, and $s\in\{1,2\}$,
$r_k^s|D^s(\chi_km_v)|\lesssim b_v\mathbf 1_{B(z_{i(v)},4r_k)}$.
For any $\lambda\in(0,\infty)$ and any scalars $\{d_i\}_{i\in\mathcal I}$,
using $L^p$ duality, H\"older's inequality, and \eqref{eq:spatial-embedding}
with $q=\frac{p}{p-1}$, we obtain
\begin{equation}\label{eq:spatial-synthesis}
 \left\|\sum_{k=0}^J\sum_{i\in\mathcal I\cap I_k}
 d_i\mathbf 1_{B(z_i,\lambda r_k)}\right\|_{L^p(\mathbb R^2)}
 \lesssim
 \left[\sum_{k=0}^J r_k^2\sum_{i\in\mathcal I\cap I_k}|d_i|^p\right]^{\frac{1}{p}},
\end{equation}
where the implicit positive constant depends only on $p$ and $\lambda$.
Thus,
\begin{align}
 &\left\|D^2\sum_{(u,v)\in\mathcal A}
       \chi_{|v|}m_v(P_v-P_u)\right\|_{L^p(\mathbb R^2)}^p\notag\\
 &\quad\lesssim\sum_{k=1}^J r_k^2\sum_{i\in\mathcal I\cap I_k}
   \left\{\sum_{\genfrac{}{}{0pt}{}{(u,v)\in\mathcal A}{i(v)=i}}
      b_v\left[\frac{|G_v-G_u|}{r_k}
      +\frac{|(P_v-P_u)(a_i)|}{r_k^2}\right]\right\}^p\notag\\
 &\quad\leq\sum_{(u,v)\in\mathcal A}b_vr_{|v|}^2
      \left[\frac{|G_v-G_u|}{r_{|v|}}
      +\frac{|(P_v-P_u)(a_{i(v)})|}{r_{|v|}^2}\right]^p
 \lesssim\mathcal E(P),\label{eq:error-energy}
\end{align}
where the first inequality used \eqref{eq:error-derivative} with
$\eta=\chi_km_v$, $L=P_v-P_u$, $r=r_k$, and $x_0=a_i$ on
$B(z_i,4r_k)$, as well as \eqref{eq:spatial-synthesis} with $\lambda=4$,
the second step used H\"older's inequality and
$\sum_{v:\,i(v)=i}b_v=1$ from Lemma~\ref{lem:product-weights}\textup{(ii)},
and the last used \eqref{eq:jet-energy}.

\emph{Step 3:} We estimate the sum over the unmarked edges in
\eqref{eq:synthesis}. For $k\in\{1,\ldots,J\}$, we define
\[
 U_k:=\chi_k\sum_{\genfrac{}{}{0pt}{}{|v|=k}{(\pi(v),v)\notin\mathcal A}}
      m_v(P_v-P_{\pi(v)}).
\]
For $Q\in\mathcal Q_k$ and $x\in Q$, the two spatial indices of any
edge contributing to $D^2U_k(x)$ belong to $\mathcal I(k,Q)$ by
\eqref{eq:adjacent-centers} and the support of $m_v$. Since the edge is
unmarked, both indices satisfy
Definition~\ref{def:spatial-index-cases}\textup{(\ref*{case:triangle})}
and hence $P_v-P_{\pi(v)}=P_{i(v)}-P_{i(\pi(v))}$ by
Definition~\ref{def:admissible-family}\textup{(iii)}.
Using \eqref{eq:error-derivative} with $\eta=\chi_km_v$,
$L=P_v-P_{\pi(v)}$, $r=r_k$, and $x_0=x_Q$, we obtain
\begin{align}
 |D^2U_k(x)|
 &\lesssim\sum_{\genfrac{}{}{0pt}{}{|v|=k,\,(\pi(v),v)\notin\mathcal A}
 {x\in B(z_{i(v)},4r_k)}}
 b_v\left[\frac{|\nabla(P_{i(v)}-P_{i(\pi(v))})|}{r_k}
 +\frac{|(P_{i(v)}-P_{i(\pi(v))})(x_Q)|}{r_k^2}\right]\notag\\
 &\lesssim d_{k,Q}\sum_{i\in\mathcal I(k,Q)\cap I_k}\sum_{v:\,i(v)=i}b_v
 =d_{k,Q}\#[\mathcal I(k,Q)\cap I_k]
 \lesssim d_{k,Q},\label{eq:triangle-single-level}
\end{align}
where the second inequality used the definition of $d_{k,Q}$, the equality
used Lemma~\ref{lem:product-weights}\textup{(ii)}, and the last inequality
used $\#\mathcal I(k,Q)\lesssim1$.

We claim that, for any $x\in\mathbb R^2$,
\begin{equation}\label{eq:unmarked-pointwise}
 \left|\sum_{k=1}^J D^2U_k(x)\right|
 \lesssim
 \sum_{k,Q}d_{k,Q}\mathbf 1_{Q\cap\Omega_k}(x)
 +\sum_{\genfrac{}{}{0pt}{}{(k,Q)}{\mathcal I(k,Q)\text{ contains a flat index}}}
       d_{k,Q}\mathbf 1_Q(x),
\end{equation}
where both sums are taken over $k\in\{1,\ldots,J\}$ and $Q\in\mathcal Q_k$
subject to the indicated conditions. Assume for the moment that
\eqref{eq:unmarked-pointwise} holds. Then
\begin{align*}
 &\left\|\sum_{k=1}^J D^2U_k\right\|_{L^p(\mathbb R^2)}^p\\
 &\quad\lesssim\sum_{k,Q}|Q\cap\Omega_k|d_{k,Q}^{\,p}
 +\left\|\sum_{\genfrac{}{}{0pt}{}{(k,Q)}{\mathcal I(k,Q)\text{ contains a flat index}}}
 d_{k,Q}\mathbf 1_Q\right\|_{L^p(\mathbb R^2)}^p\\
 &\quad\lesssim\sum_{k,Q}|Q\cap\Omega_k|d_{k,Q}^{\,p}
 +\sum_{\ell=0}^J r_\ell^2
 \sum_{\genfrac{}{}{0pt}{}{j\in\mathcal I\cap I_\ell}{j\text{ is flat}}}
 \left[\sum_{(k,Q):\,j\in\mathcal I(k,Q)}d_{k,Q}\right]^p\\
 &\quad\lesssim\sum_\nu|\lambda_\nu(f)|^p,
\end{align*}
where the first inequality used $\sum_{k=1}^J\mathbf 1_{\Omega_k}\lesssim1$,
the second used
\eqref{eq:spatial-synthesis} and $Q\subset B(z_j,\lambda r_\ell)$ for any
flat $j\in\mathcal I(k,Q)\cap I_\ell$ and a fixed absolute $\lambda$,
and the third used $r_\ell\sim r_k$, $\#\mathcal I(k,Q)\lesssim1$,
$\#\{(k,Q):j\in\mathcal I(k,Q)\}\lesssim1$, and
\eqref{eq:local-functional-sum}.
Since $D^2P_{\emptyset}=0$, from \eqref{eq:synthesis}, \eqref{eq:error-energy}, and
the estimate for $\sum_{k=1}^J D^2U_k$, it follows that
\eqref{eq:synthesis-bound} holds. Since $S(P)|_E=f$, from
\eqref{eq:trace-norm} and \eqref{eq:synthesis-bound} it follows that
\[
 \|f\|_{\dot W^{2,p}(E)}^p
 \leq\|D^2S(P)\|_{L^p(\mathbb R^2)}^p
 \lesssim\mathcal E(P)+\sum_\nu|\lambda_\nu(f)|^p .
\]
Taking the infimum over admissible $P$ gives the upper bound in
\eqref{eq:trace-localization}.

It remains to prove \eqref{eq:unmarked-pointwise}.
Fix $x\in\mathbb R^2$. For any $k\in\{1,\ldots,J\}$, let $Q_k(x)$ be the unique
square in $\mathcal Q_k$ containing $x$. If $x\in\Omega_k$ or
$\mathcal I(k,Q_k(x))$ contains a flat index, then
\eqref{eq:triangle-single-level} gives
$|D^2U_k(x)|\lesssim d_{k,Q_k(x)}$. If $D^2U_k(x)\ne0$, then
$x\in\supp\chi_k\subset\{y:\dist(y,E)<3r_k\}$, which, together with
$r_J\leq r_k$, implies $\max\{\dist(x,E),r_J\}\leq3r_k$.
Thus, it remains to estimate the sum
of $D^2U_k(x)$ over the levels $k$ for which
$\max\{\dist(x,E),r_J\}<\frac{r_{k+1}}{2}$ and
$\mathcal I(k,Q_k(x))$ contains no flat index.
To this end, let $[a,b]$ be a maximal interval of consecutive levels in
$\{1,\ldots,J\}$ on which both conditions hold. For
$k\in\{a,\ldots,b\}$ and $y\in B(x,\frac{r_b}{4})$, the estimate
$\dist(y,E)\leq\dist(x,E)+\frac{r_b}{4}<r_k$ gives $\chi_k(y)=1$.
By \eqref{eq:psi} and $z_o\in E$, we find that $i\in\mathcal I(k,Q_k(x))$
whenever $i\in I_{k-1}\cup I_k$ and $\psi_i(y)\ne0$.
If $v\in\mathcal T$ satisfies $|v|=k$ and $m_v(y)\ne0$, then, using
\eqref{eq:mass-function} and \eqref{eq:refinement}, we obtain
$\psi_{i(\pi(v))}(y)\geq c_{i(\pi(v)),i(v)}\psi_{i(v)}(y)>0$.
Thus, both $i(\pi(v))$ and $i(v)$ belong to $\mathcal I(k,Q_k(x))$.
Since $\mathcal I(k,Q_k(x))$ contains no flat index, it follows that
$(\pi(v),v)\notin\mathcal A$. Using the definition of $U_k$ and
\eqref{eq:local-marginal}, we obtain
\[
 U_k(y)=\sum_{|v|=k}m_v(y)P_v(y)-\sum_{|u|=k-1}m_u(y)P_u(y).
\]
Thus, on $B(x,\frac{r_b}{4})$,
\[
 \sum_{k=a}^b U_k=\sum_{|v|=b}m_vP_v-\sum_{|v|=a-1}m_vP_v.
\]

For $j\in\{a-1,b\}\setminus\{0\}$ and $y\in B(x,\frac{r_b}{4})$, any
$i\in I_j$ with $\psi_i(y)\ne0$ belongs to $\mathcal I(a,Q_a(x))$ if
$j=a-1$ and to $\mathcal I(b,Q_b(x))$ if $j=b$. Thus, $i$ satisfies
Definition~\ref{def:spatial-index-cases}\textup{(\ref*{case:triangle})}.
Definition~\ref{def:admissible-family}\textup{(iii)} gives
$P_v=P_{i(v)}$ whenever $|v|=j$ and $m_v(y)\ne0$. Using
\eqref{eq:mass-function} and Lemma~\ref{lem:product-weights}\textup{(ii)},
we obtain, on $B(x,\frac{r_b}{4})$,
\[
 \sum_{|v|=j}m_vP_v
 =\sum_{\genfrac{}{}{0pt}{}{i\in I_j}
 {i\text{ satisfies Definition~\ref{def:spatial-index-cases}\textup{(\ref*{case:triangle})}}}}
 \psi_iP_i.
\]
For $j\in\{a-1,b\}\setminus\{0\}$, take $k=a-1$ when $j=a-1$ and $k=b+1$
when $j=b$. For any $i'\in I_j$ with $\psi_{i'}(x)\ne0$, using
\eqref{eq:error-derivative} with $\eta=\psi_i$, $L=P_i-P_{i'}$,
$r=r_k$, and $x_0=x_{Q_k(x)}$, we obtain
\[
 \left|D^2\left[\sum_{|v|=j}m_vP_v\right](x)\right|
 =\left|D^2\left[\sum_{\genfrac{}{}{0pt}{}{i\in I_j}
 {i\text{ satisfies Definition~\ref{def:spatial-index-cases}\textup{(\ref*{case:triangle})}}}}
 \psi_i(P_i-P_{i'})\right](x)\right|
 \lesssim d_{k,Q_k(x)},
\]
where the equality used $\sum_{i\in I_j}\psi_i=1$ near $x$ and the
inequality also used \eqref{eq:psi}, $r_j\sim r_k$, and
$i,i'\in\mathcal I(k,Q_k(x))$ whenever $x\in\supp\psi_i$.
Since $D^2(m_{\emptyset}P_{\emptyset})=0$, from these estimates we deduce that
\[
 \left|\sum_{k=a}^b D^2U_k(x)\right|
 \lesssim\sum_{k\in\{a-1,b+1\}\cap\{1,\ldots,J\}}d_{k,Q_k(x)}.
\]
For any $k\in\{a-1,b+1\}\cap\{1,\ldots,J\}$, since the scale condition
defining $[a,b]$ holds at level $b$ and $r_{b+1}\leq r_k$, it follows that
$\max\{\dist(x,E),r_J\}<\frac{r_{b+1}}{2}\leq r_k$.
If $\mathcal I(k,Q_k(x))$ contains no flat index, then the maximality of
$[a,b]$ gives $\frac{r_{k+1}}{2}\leq\max\{\dist(x,E),r_J\}$ and hence
$x\in\Omega_k$ because $\max\{\dist(x,E),r_J\}\leq r_k$.
For any level $k$ at which $x\in\Omega_k$ or $\mathcal I(k,Q_k(x))$
contains a flat index, $d_{k,Q_k(x)}$ is used to estimate $|D^2U_k(x)|$
by \eqref{eq:triangle-single-level}. In addition, $d_{k,Q_k(x)}$ occurs
in the bounds for at most two maximal intervals because at most one maximal interval
starts at $k+1$ and at most one ends at $k-1$. Summing the bounds for
the individual levels and for the maximal intervals gives
\eqref{eq:unmarked-pointwise}.
This completes the proof of Lemma~\ref{lem:trace-localization}.
\end{proof}

\subsection{Linear Extension, Trace Formulas, and Depth on Finite Sets}
\label{sec:extension-proof}

In this subsection, we prove Theorems~\ref{thm:main} and~\ref{thm:trace}
for finite sets and establish a depth lower bound for linear extension
operators.

Let $E\subset\mathbb R^2$ be finite.
If $E=\emptyset$, then the zero extension gives \eqref{eq:main}. Using
the constant extension when $\#E=1$, we obtain \eqref{eq:main} and
$\|f\|_{\dot W^{2,p}(E)}=0$, which gives \eqref{eq:trace-functionals}
with $k=1$ and $\ell_1=0$. Henceforth $\#E\geq2$.

\begin{proof}[Proof of Theorem~\ref{thm:main} for finite sets]
For $\mathcal P$ as in Lemma~\ref{lem:selection}\textup{(i)} and $S$ as in
\eqref{eq:synthesis}, we define $T_{E,p}f:=S(\mathcal P f)$ for any
$f\in\dot W^{2,p}(E)$. By the linearity of $\mathcal P$ and $S$ and the
identity $S(P)|_E=f$ for any admissible family $P$ for $f$, we obtain a
linear extension operator $T_{E,p}$ to $\mathbb R^2$.
Using \eqref{eq:synthesis-bound}, \eqref{eq:energy-bound}, and
\eqref{eq:trace-localization}, we obtain
\[
 \|D^2T_{E,p}f\|_{L^p(\mathbb R^2)}^p
 \lesssim\mathcal E(\mathcal P f)+\sum_\nu|\lambda_\nu(f)|^p
 \lesssim\|f\|_{\dot W^{2,p}(E)}^p,
\]
where we took the infimum over extensions of $f$ in \eqref{eq:energy-bound},
and the implicit positive constants depend only on $p$.
This completes the proof of Theorem~\ref{thm:main} for finite sets.
\end{proof}

\begin{proof}[Proof of Theorem~\ref{thm:trace}]
By the graph $p$-sparsification result (see \cite[following (73)]{Naor}),
we obtain nonnegative weights $\widetilde w_{ab}$ on unordered pairs of
distinct members of $\Lambda$, with at most $C\#\Lambda$ nonzero weights
for an absolute constant $C$, such that, for any $f\in\dot W^{2,p}(E)$,
\[
 \sum_{\{a,b\}\subset\Lambda} w_{ab}|a(f)-b(f)|^p
 \sim\sum_{\{a,b\}\subset\Lambda}\widetilde w_{ab}|a(f)-b(f)|^p,
\]
where $w_{ab}$ and $\Lambda$ are as in Lemma~\ref{lem:selection}\textup{(ii)}.
Using this equivalence, \eqref{eq:marked-pairs}, and
\eqref{eq:trace-localization}, we obtain \eqref{eq:trace-functionals}.
From Lemmas~\ref{lem:selection}\textup{(ii)} and \ref{lem:trace-localization}
and the bound $C\#\Lambda$ on the number of nonzero weights, we deduce
that the number of functionals is at most $C\#E$.
The depth bound follows from the same two lemmas and the fact that the
difference of two functionals of depth at most three has depth at most six.
This completes the proof of Theorem~\ref{thm:trace}.
\end{proof}

We next ask whether the extension operator in Theorem~\ref{thm:main}
can be chosen with depth bounded independently of the finite set $E$.
Fefferman \cite[Section~0]{FeffermanBoundedDepth} introduced bounded
depth for linear extension operators in the $C^m$ setting.
For a finite set $E\subset\mathbb R^2$ and a linear extension operator
$T:\dot W^{2,p}(E)\to\dot W^{2,p}(\mathbb R^2)$ with $p\in(1,\infty)$, write
$(Tf)(x)=\sum_{a\in E}\lambda_T(x,a)f(a)$ for any $x\in\mathbb R^2$ and
$f\in\dot W^{2,p}(E)$. The \emph{depth} of $T$ is the largest number of
point values of $f$ used in evaluating $Tf$ at a single point, namely,
\[
  \operatorname{depth}(T)
  :=\sup_{x\in\mathbb R^2}\#\{a\in E:\lambda_T(x,a)\ne0\}.
\]

For $p\in(2,\infty)$, Fefferman, Israel, and Luli showed that the norm
and depth cannot both be bounded independently of the finite set $E$
(see \cite[Theorem~1]{FILDepth}). This answered a question of Israel
(see \cite[Open Problem~1]{Israel}). We prove the corresponding result
for $p\in(1,2)$ on finite subsets of two parallel lines.

\begin{theorem}\label{thm:depth}
Given $p\in(1,2)$, $A\in[1,\infty)$, and a positive integer $D$,
there exists a finite set $E\subset\mathbb R^2$ contained in the union of
two parallel lines such that no linear extension operator from
$\dot W^{2,p}(E)$ to $\dot W^{2,p}(\mathbb R^2)$ with depth at most $D$
satisfies \eqref{eq:main} with $A$ in place of $C_p$.
\end{theorem}

We prove Theorem~\ref{thm:depth} by establishing a quantitative lower bound
on the depth for the following sets. For any integer $N\geq2$, let
\begin{equation}\label{eq:depth-parameters}
  X_N:=\left\{\frac{2j-1}{2N}:j=1,\ldots,N\right\},
  \quad \delta_N:=N^{-\frac{1}{2-p}},
\end{equation}
where $\delta_N$ is defined for $p\in(1,2)$. The set
\begin{equation}\label{eq:depth-set}
  E_N:=\{\mathbf{0}\}\cup(X_N\times\{0,\delta_N\})
\end{equation}
has $2N+1$ points on two horizontal lines, where $\mathbf{0}$ is the origin
of $\mathbb R^2$.

\begin{theorem}\label{thm:quantitative-depth}
Fix $p\in(1,2)$, $A\in[1,\infty)$, and integers $N\geq2$ and $D\geq1$.
If $T:\dot W^{2,p}(E_N)\to\dot W^{2,p}(\mathbb R^2)$ is a linear extension
operator of depth at most $D$ satisfying \eqref{eq:main} with $A$ in
place of $C_p$, then
\[
  c_pN\leq A^pD,
\]
where $c_p$ is a positive constant depending only on $p$. Moreover,
\[
 \#\left\{a\in X_N:\lambda_T((0,1),(a,\delta_N))\ne0\right\}
 \geq c_p A^{-p}N.
\]
\end{theorem}

Applying the local affine approximation estimate (see \cite[Lemma~1]{CI})
on a square and taking boundary values by continuity, we obtain the following
lemma.

\begin{lemma}
Let $Q\subset\mathbb R^2$ be an open square, and let $\overline Q$ denote its closure.
For any $r\in(1,2)$, $F\in W^{2,r}(Q)$, and $x,y\in\overline Q$,
\begin{equation}\label{eq:square-affine-remainder}
  |F(y)-F(x)-(\nabla F)_Q\cdot(y-x)|
  \lesssim |y-x|^{2-\frac{2}{r}}\|D^2F\|_{L^r(Q)},
\end{equation}
and, in particular, for any $t\in(0,\infty)$ and
$(x_1,x_2),(x_1,x_2+t)\in\overline Q$,
\begin{equation}\label{eq:depth-secant}
  \left|\frac{F(x_1,x_2+t)-F(x_1,x_2)}{t}-(\partial_2F)_Q\right|
  \lesssim t^{1-\frac{2}{r}}\|D^2F\|_{L^r(Q)},
\end{equation}
where the implicit positive constants depend only on $r$.
\end{lemma}
We also need the following lemma.
\begin{lemma}\label{lem:strip-estimates}
Let $N\geq2$ be an integer, and let $X_N$ be as in \eqref{eq:depth-parameters}.
Let $S_N:=(0,1)\times(0,\frac{1}{N})$ and $R:=(0,3)\times(0,1)$.
For any $u\in W^{1,1}((0,1)^2)$,
\begin{equation}\label{eq:strip-unit-mean}
 |u_{S_N}-u_{(0,1)^2}|\leq\int_{(0,1)^2}|\partial_2u|,
\end{equation}
and for any $u\in W^{1,1}(R)$,
\begin{equation}\label{eq:strip-difference}
 |u_{S_N}-u_{S_N+(2,0)}|\lesssim \|\nabla u\|_{L^1(R)},
\end{equation}
where the implicit positive constant is absolute. For any
$r\in(1,2)$, $\delta\in(0,\frac{1}{N}]$, and $F\in W^{2,r}((0,1)^2)$,
\begin{equation}\label{eq:depth-row}
 \left|\frac{1}{N}\sum_{a\in X_N}
     \frac{F(a,\delta)-F(a,0)}{\delta}-(\partial_2F)_{S_N}\right|
 \lesssim (N\delta^{2-r})^{-\frac{1}{r}}\|D^2F\|_{L^r(S_N)}
\end{equation}
and
\begin{equation}\label{eq:depth-unit}
 |F(0,1)-F(\mathbf{0})-(\partial_2F)_{S_N}|
 \lesssim \|D^2F\|_{L^r((0,1)^2)},
\end{equation}
where the implicit positive constants depend only on $r$.
\end{lemma}

\begin{proof}
By the fundamental theorem of calculus, for almost every $x\in(0,1)$ we obtain
\[
 \left|N\int_0^{\frac{1}{N}}u(x,y)\,dy-\int_0^1u(x,y)\,dy\right|
 \leq\int_0^1|\partial_2u(x,s)|\,ds.
\]
Integrating in $x$ gives \eqref{eq:strip-unit-mean}. For $u\in W^{1,1}(R)$,
applying \eqref{eq:strip-unit-mean} to $u$ and $u(\cdot+(2,0))$ on $(0,1)^2$
and using the triangle inequality, we obtain
\[
 |u_{S_N}-u_{S_N+(2,0)}|
 \leq \|\partial_2u\|_{L^1(R)}+\|u-u_R\|_{L^1(R)}
 \lesssim \|\nabla u\|_{L^1(R)},
\]
where the last inequality used the Poincar\'e inequality on $R$.
By \eqref{eq:depth-secant} on the squares
$Q_a:=(a-\frac{1}{2N},a+\frac{1}{2N})\times(0,\frac{1}{N})$ for $a\in X_N$ and
H\"older's inequality, we obtain
\begin{align*}
 \left|\frac{1}{N}\sum_{a\in X_N}
     \frac{F(a,\delta)-F(a,0)}{\delta}-(\partial_2F)_{S_N}\right|
 &\lesssim \frac{\delta^{1-\frac{2}{r}}}{N}
                      \sum_{a\in X_N}\|D^2F\|_{L^r(Q_a)}\\
 &\leq (N\delta^{2-r})^{-\frac{1}{r}}\|D^2F\|_{L^r(S_N)}.
\end{align*}
This gives \eqref{eq:depth-row}.
From \eqref{eq:strip-unit-mean} for $u=\partial_2F$ and
\eqref{eq:depth-secant} on $(0,1)^2$ with $(x_1,x_2)=\mathbf{0}$ and $t=1$,
we deduce \eqref{eq:depth-unit}.
This completes the proof of Lemma~\ref{lem:strip-estimates}.
\end{proof}

For $p\in(1,\infty)$, a finite set $E\subset\mathbb R^2$, and $S\subset E$, let
$u:E\to\mathbb R$ vanish on $E\setminus S$. If $r\in(0,\infty)$ satisfies
$B(a,r)\cap E=\{a\}$ for any $a\in S$, then
\begin{equation}\label{eq:separated-point-bound}
 \|u\|_{\dot W^{2,p}(E)}^p
 \lesssim r^{2-2p}\sum_{a\in S}|u(a)|^p ,
\end{equation}
where the implicit positive constant depends only on $p$. Indeed, for a fixed
$\eta\in C_{\mathrm{c}}^\infty(B(\mathbf{0},\frac{1}{4}))$ with $\eta(\mathbf{0})=1$,
note that the sum $F:=\sum_{a\in S}u(a)\eta(\frac{\cdot-a}{r})$ satisfies
$F|_E=u$.
Using \eqref{eq:trace-norm}, we obtain
\begin{align*}
 \|u\|_{\dot W^{2,p}(E)}^p
 &\leq\|D^2F\|_{L^p(\mathbb R^2)}^p\\
 &=r^{-2p}\sum_{a\in S}|u(a)|^p
   \int_{\mathbb R^2}\left|D^2\eta\left(\frac{x-a}{r}\right)\right|^p\,d x\\
 &=r^{2-2p}\|D^2\eta\|_{L^p(\mathbb R^2)}^p\sum_{a\in S}|u(a)|^p,
\end{align*}
where the first equality used the pairwise disjointness
of the balls $B(a,\frac{r}{4})$ for $a\in S$.

Now, we are ready to prove Theorem \ref{thm:quantitative-depth}.
\begin{proof}[Proof of Theorem~\ref{thm:quantitative-depth}]
Let $X_N$ and $\delta_N$ be as in \eqref{eq:depth-parameters} and $E_N$
as in \eqref{eq:depth-set}. Note that $\delta_N<\frac{1}{N}$ and
$N\delta_N^{2-p}=1$.
Let $T$ be as in Theorem~\ref{thm:quantitative-depth}. We define
\[
 I:=\{a\in X_N:\lambda_T((0,1),(a,\delta_N))\ne0\},
 \quad f:=\left.\delta_N\mathbf 1_{I\times\{\delta_N\}}\right|_{E_N}.
\]
Since the affine function $P(x,y):=y$ satisfies
$\|P|_{E_N}\|_{\dot W^{2,p}(E_N)}=0$ and $E_N$ contains three
noncollinear points, it follows from
$\|D^2T(P|_{E_N})\|_{L^p(\mathbb R^2)}
\leq A\|P|_{E_N}\|_{\dot W^{2,p}(E_N)}=0$ and
$T(P|_{E_N})|_{E_N}=P|_{E_N}$ that $T(P|_{E_N})=P$. Since $f(b)=P(b)$
for any $b\in E_N$ with $\lambda_T((0,1),b)\ne0$,
it follows that
\begin{align*}
 (Tf)(0,1)-(Tf)(0,0)
 &=\sum_{b\in E_N}\lambda_T((0,1),b)f(b)-(Tf)(0,0)\\
 &=\sum_{b\in E_N}\lambda_T((0,1),b)P(b)-(Tf)(0,0)\\
 &=[T(P|_{E_N})](0,1)-(Tf)(0,0)\\
 &=P(0,1)-f(0,0)=1.
\end{align*}
By $(Tf)|_{E_N}=f$ and the definition of $f$, we obtain
$\frac{1}{N}\sum_{a\in X_N}\frac{(Tf)(a,\delta_N)-(Tf)(a,0)}{\delta_N}=\frac{\#I}{N}$.
Applying \eqref{eq:depth-unit} with $F=Tf$ and $r=p$ and
\eqref{eq:depth-row} with $F=Tf$, $r=p$, and $\delta=\delta_N$, we obtain
\begin{align*}
 \left|1-\frac{\#I}{N}\right|
 &\leq \left|1-[\partial_2(Tf)]_{S_N}\right|
       +\left|[\partial_2(Tf)]_{S_N}-\frac{\#I}{N}\right|\\
 &\lesssim \|D^2(Tf)\|_{L^p((0,1)^2)}
       +(N\delta_N^{2-p})^{-\frac{1}{p}}\|D^2(Tf)\|_{L^p(S_N)}\\
 &\lesssim \|D^2(Tf)\|_{L^p(\mathbb R^2)},
\end{align*}
where the last inequality used $N\delta_N^{2-p}=1$. Using this estimate and
$1\leq\frac{\#I}{N}+|1-\frac{\#I}{N}|$, we obtain
\[
 1\lesssim \frac{\#I}{N}+\|D^2(Tf)\|_{L^p(\mathbb R^2)}
 \lesssim \frac{\#I}{N}+A(\#I\,\delta_N^{2-p})^{\frac{1}{p}}
 \lesssim A\left(\frac{\#I}{N}\right)^{\frac{1}{p}},
\]
where the second inequality used \eqref{eq:separated-point-bound} with
radius $\delta_N$.
Thus, $c_pN\leq A^p\#I\leq A^pD$
for some positive constant $c_p$ depending only on $p$.
This completes the proof of Theorem~\ref{thm:quantitative-depth}.
\end{proof}
Using Theorem \ref{thm:quantitative-depth}, 
we show Theorem \ref{thm:depth}.
\begin{proof}[Proof of Theorem~\ref{thm:depth}]
By choosing an integer $N\geq2$ with $N\in(\frac{A^pD}{c_p},\infty)$ in
Theorem~\ref{thm:quantitative-depth}, we obtain the required set $E_N$.
This completes the proof of Theorem~\ref{thm:depth}.
\end{proof}

\subsection{Counterexamples for Trace Formulas and Extension Estimates}
\label{sec:trace-counterexamples}

This subsection gives counterexamples for trace formulas and shows the
dependence of the extension operator on $p$.

For $p\in(1,\infty)$ and an integer $N\geq2$, let
$E_-:=(\{0,\frac{1}{N},\frac{2}{N},\ldots,1\}\times\{0\})
\cup(X_N\times\{N^{-2+\frac{1}{p}}\})$, $E_+:=E_-+(2,0)$, and
$E:=E_-\cup E_+$, where $X_N$ is as in \eqref{eq:depth-parameters}.
For $(x,y)\in E$, define
\begin{equation}\label{eq:subset-test-functions}
 g_0(x,y):=\mathbf 1_{E_-}(x,y),\quad
 g_1(x,y):=xg_0(x,y),\quad f(x,y):=yg_0(x,y).
\end{equation}
Let $\chi\in C^\infty_{\mathrm{c}}(\mathbb R^2)$ be fixed with $\chi=1$ on
$[0,1]^2$ and $\chi=0$ on $[2,3]\times[0,1]$. By $\chi|_E=g_0$,
$(x\chi)|_E=g_1$, and \eqref{eq:trace-norm}, we obtain
\begin{equation}\label{eq:subset-test-upper}
 \|g_0\|_{\dot W^{2,p}(E)}+\|g_1\|_{\dot W^{2,p}(E)}\lesssim 1,
\end{equation}
where the implicit positive constant depends only on $p$.

Let $F\in\dot W^{2,p}(\mathbb R^2)$ satisfy $F|_E=f$. For any $a\in\mathbb R$ with
$a+\frac{1}{2N}\in X_N\cup(2+X_N)$, let
$Q:=(a,a+\frac{1}{N})\times(0,\frac{1}{N})$.
Applying \eqref{eq:square-affine-remainder} with $r=\frac{2p}{p+1-\theta_p}$
(where $\theta_p$ is as in Theorem~\ref{thm:subset-trace}) and
$y=(a+\frac{1}{2N},N^{-2+\frac{1}{p}})$ first for $x=(a,0)$ and then for
$x=(a+\frac{1}{N},0)$, we obtain, respectively,
\[
 \left|F\left(a+\frac{1}{2N},N^{-2+\frac{1}{p}}\right)-F(a,0)
 -\frac{(\partial_1F)_Q}{2N}-N^{-2+\frac{1}{p}}(\partial_2F)_Q\right|
 \lesssim N^{-2+\frac{2}{r}}\|D^2F\|_{L^r(Q)}
\]
and
\[
 \left|F\left(a+\frac{1}{2N},N^{-2+\frac{1}{p}}\right)
 -F\left(a+\frac{1}{N},0\right)
 +\frac{(\partial_1F)_Q}{2N}-N^{-2+\frac{1}{p}}(\partial_2F)_Q\right|
 \lesssim N^{-2+\frac{2}{r}}\|D^2F\|_{L^r(Q)}.
\]
Note that $F|_E=f$ implies
\[
 F\left(a+\frac{1}{2N},N^{-2+\frac{1}{p}}\right)
 =N^{-2+\frac{1}{p}}\mathbf 1_{[0,1]}(a)\ \text{and}\
 F(a,0)=F\left(a+\frac{1}{N},0\right)=0.
\]
By adding the expressions inside the two absolute values and using these
identities, we obtain
\[
 \left|\mathbf 1_{[0,1]}(a)-(\partial_2F)_Q\right|
 \lesssim N^{\frac{2}{r}-\frac{1}{p}}\|D^2F\|_{L^r(Q)}
 \leq N^{\frac{1}{p}}\|D^2F\|_{L^p(Q)},
\]
where the last inequality used H\"older's inequality. By averaging over the
$N$ squares in $S_N$ and those in $S_N+(2,0)$, with $S_N$ as in
Lemma~\ref{lem:strip-estimates}, and using
\eqref{eq:strip-difference} for $u=\partial_2F$, we obtain
\[
 1\leq |1-(\partial_2F)_{S_N}|+|(\partial_2F)_{S_N+(2,0)}|+|(\partial_2F)_{S_N}-(\partial_2F)_{S_N+(2,0)}|\lesssim \|D^2F\|_{L^p(\mathbb R^2)},
\]
where the second inequality also used H\"older's inequality. Taking the
infimum over all extensions $F\in\dot W^{2,p}(\mathbb R^2)$ of $f$ gives
\begin{equation}\label{eq:subset-test-lower}
 \|f\|_{\dot W^{2,p}(E)}\gtrsim 1,
\end{equation}
where the implicit positive constant depends only on $p$.

\begin{proof}[Proof of Theorem~\ref{thm:subset-trace}]
Let $f$ be as in \eqref{eq:subset-test-functions}. For any $S\subset E$,
choose $E'\in\{E_-,E_+\}$ such that
$\#(S\cap E')=\min\{\#(S\cap E_-),\#(S\cap E_+)\}$. We first prove
\begin{equation}\label{eq:subset-local-comparison}
 \|f|_S\|_{\dot W^{2,p}(S)}\lesssim
 \left[\frac{\#(S\cap E')}{N}\right]^{\frac{\theta_p}{p}}
 \left[\|g_0|_S\|_{\dot W^{2,p}(S)}+\|g_1|_S\|_{\dot W^{2,p}(S)}\right],
\end{equation}
where the implicit positive constant depends only on $p$.
For $\#(S\cap E')\leq2$, we choose $b,c\in\mathbb R$ such that $y=b+cx$ for any
$(x,y)\in S\cap E'$. If $S\cap E'=\emptyset$, then we take $b=c=0$.
If $S\cap E'=\{(x_1,y_1)\}$, then we take $b=y_1$ and $c=0$.
If $S\cap E'=\{(x_1,y_1),(x_2,y_2)\}$ with two distinct points, then we take
$c=\frac{y_2-y_1}{x_2-x_1}$ and $b=y_1-cx_1$. In the last case, the
definitions of $E_-$ and $E_+$ give $|x_2-x_1|\geq\frac{1}{2N}$ and
$|y_2-y_1|\leq N^{-2+\frac{1}{p}}$, which imply $|c|\leq 2N^{-1+\frac{1}{p}}$ and
$|b|\leq N^{-2+\frac{1}{p}}+3|c|$. By these choices and
$f-bg_0-cg_1=(y-b-cx)\mathbf 1_{E_-}$ on $E$, we obtain
\begin{equation}\label{eq:subset-small-affine}
 |b|+|c|\lesssim N^{-1+\frac{1}{p}}\ \text{and}\
 (f-bg_0-cg_1)|_S=
 \begin{cases}
 0 & \text{if }E'=E_-,\\
 (y-b-cx)|_S & \text{if }E'=E_+.
 \end{cases}
\end{equation}
If $S\cap E'=\emptyset$, then $f|_S$ is the restriction of an affine function.
For $\#(S\cap E')\in\{1,2\}$, by \eqref{eq:subset-small-affine} and
$N^{-1+\frac{1}{p}}\leq[\frac{\#(S\cap E')}{N}]^{\frac{\theta_p}{p}}$, we obtain
\eqref{eq:subset-local-comparison}.

If $\#(S\cap E')\in[3,\infty)$, then we first estimate
$\|g_1|_S\|_{\dot W^{2,p}(S)}$ from below. Note that both $S\cap E_-$ and $S\cap E_+$
have at least $\#(S\cap E')$ points on the two horizontal lines at heights
$0$ and $N^{-2+\frac{1}{p}}$. In either set, we choose a line containing at
least $\frac{\#(S\cap E')}{2}$ points of that set and denote the
leftmost and rightmost of those points by $(x_1,y)$ and $(x_2,y)$,
respectively. Since the chosen line contains at least two points and the
first coordinates at the two heights lie in $\frac{1}{N}\mathbb{Z}$ and
$\frac{1}{2N}+\frac{1}{N}\mathbb{Z}$, respectively, it follows that
$x_2-x_1\geq\max\{\frac{1}{N},\frac{\#(S\cap E')-2}{2N}\}
 \geq\frac{\#(S\cap E')}{4N}$.
By \eqref{eq:subset-test-functions}, we obtain
\begin{equation}\label{eq:subset-g1-secant}
 \frac{g_1(x_2,y)-g_1(x_1,y)}{x_2-x_1}
 =\begin{cases}
 1 & \text{if the points belong to }S\cap E_-,\\
 0 & \text{if the points belong to }S\cap E_+.
 \end{cases}
\end{equation}
Let $G\in\dot W^{2,p}(\mathbb R^2)$ be any extension of $g_1|_S$. Applying
\eqref{eq:depth-secant} on $(-1,4)^2$ with the coordinates interchanged,
$r=\frac{2p}{p+1-\theta_p}$, and $t=x_2-x_1$ for either pair, we obtain
\begin{align*}
 1
 &\leq |1-(\partial_1G)_{(-1,4)^2}|+|(\partial_1G)_{(-1,4)^2}|\\
 &=\sum_{(x_1,x_2,y)}\left|\frac{G(x_2,y)-G(x_1,y)}{x_2-x_1}
                     -(\partial_1G)_{(-1,4)^2}\right|\\
 &\lesssim \sum_{(x_1,x_2,y)}(x_2-x_1)^{1-\frac{2}{r}}
                     \|D^2G\|_{L^r((-1,4)^2)}\\
 &\lesssim \left[\frac{\#(S\cap E')}{N}\right]^{1-\frac{2}{r}}
                     \|D^2G\|_{L^r((-1,4)^2)}\\
 &\lesssim \left[\frac{\#(S\cap E')}{N}\right]^{\frac{\theta_p-1}{p}}
                     \|D^2G\|_{L^p((-1,4)^2)},
\end{align*}
where the sums are taken over the two triples $(x_1,x_2,y)$ given by the
pairs in $S\cap E_-$ and $S\cap E_+$, the equality used $G|_S=g_1|_S$ and
\eqref{eq:subset-g1-secant}, the third inequality used
$x_2-x_1\geq\frac{\#(S\cap E')}{4N}$, and the last
used H\"older's inequality and $1-\frac{2}{r}=\frac{\theta_p-1}{p}$. Taking
the infimum over all such extensions $G$ gives
$\|g_1|_S\|_{\dot W^{2,p}(S)}\gtrsim
[\frac{\#(S\cap E')}{N}]^{\frac{1-\theta_p}{p}}$. Using
\eqref{eq:separated-point-bound} with radius $\frac{1}{2N}$ on $S$ for
$f|_S$ if $E'=E_-$ and $(f-y)|_S$ if $E'=E_+$, we obtain
\[
 \|f|_S\|_{\dot W^{2,p}(S)}^p
 \lesssim N^{2p-2}\sum_{(x,y)\in S\cap E'}y^p\leq\frac{\#(S\cap E')}{N}.
\]
By the lower bound for $\|g_1|_S\|_{\dot W^{2,p}(S)}$ and the upper bound
for $\|f|_S\|_{\dot W^{2,p}(S)}$, we obtain \eqref{eq:subset-local-comparison}.

Suppose that \eqref{eq:subset-trace} holds. Using \eqref{eq:subset-test-lower},
\eqref{eq:subset-trace} for $f$, $g_0$, and $g_1$, and
\eqref{eq:subset-local-comparison}, we obtain
\begin{align*}
 1
 &\lesssim \|f\|_{\dot W^{2,p}(E)}^p
 \leq\sum_{\nu=1}^L\lambda_\nu\|f|_{S_\nu}\|_{\dot W^{2,p}(S_\nu)}^p\\
 &\lesssim\max_{1\leq\nu\leq L}
 \left[\frac{\min\{\#(S_\nu\cap E_-),\#(S_\nu\cap E_+)\}}{N}\right]^{\theta_p}
 \sum_{j=0}^1\sum_{\nu=1}^L\lambda_\nu\|g_j|_{S_\nu}\|_{\dot W^{2,p}(S_\nu)}^p\\
 &\lesssim A\max_{1\leq\nu\leq L}
 \left[\frac{\min\{\#(S_\nu\cap E_-),\#(S_\nu\cap E_+)\}}{N}\right]^{\theta_p},
\end{align*}
where the last inequality also used \eqref{eq:subset-test-upper} and
the implicit positive constants depend only on $p$.
Since $\#E=4N+2\leq5N$, it follows that some $S_\nu$
has at least $c_pA^{-\frac{1}{\theta_p}}\#E$ points in each of $E_-$ and $E_+$,
where $c_p$ is a positive constant depending only on $p$.
This completes the proof of Theorem~\ref{thm:subset-trace}.
\end{proof}

\begin{proposition}\label{prop:trace-depth-sharp}
Let $p\in(1,\infty)$ and $c_0,C_0\in(0,\infty)$ with $c_0\leq C_0$. Then
there exists a finite set $E\subset\mathbb R^2$ in the union of two parallel lines
such that any finite family of linear functionals $\ell_1,\ldots,\ell_k$
on $\dot W^{2,p}(E)$ for which the inequalities
\begin{equation}\label{eq:depth-trace-comparison}
 c_0\|f\|_{\dot W^{2,p}(E)}
 \leq\left[\sum_{\nu=1}^k|\ell_\nu(f)|^p\right]^{\frac{1}{p}}
 \leq C_0\|f\|_{\dot W^{2,p}(E)}
\end{equation}
hold for any $f\in\dot W^{2,p}(E)$ contains a functional of depth at
least six.
\end{proposition}

\begin{proof}
Fix $p$, $c_0$, and $C_0$. For an integer $N\geq2$, let $E$, $E_-$, and
$E_+$ be as at the beginning of this subsection, and let $f$, $g_0$, and
$g_1$ be as in \eqref{eq:subset-test-functions}. Suppose that
\eqref{eq:depth-trace-comparison} holds with functionals of depth at most five.
For any $\nu\in\{1,\ldots,k\}$, let
$S:=\{a\in E:\ell_\nu(\mathbf 1_{\{a\}})\ne0\}$. Since $\#S\leq5$, it follows that
$\min\{\#(S\cap E_-),\#(S\cap E_+)\}\leq2$. By \eqref{eq:depth-trace-comparison},
$\ell_\nu$ vanishes on restrictions of affine functions to $E$. Using
the coefficients $b$ and $c$ from \eqref{eq:subset-small-affine}, we obtain
\[
 |\ell_\nu(f)|=|b\ell_\nu(g_0)+c\ell_\nu(g_1)|\lesssim N^{-1+\frac{1}{p}}
       [|\ell_\nu(g_0)|+|\ell_\nu(g_1)|].
\]
By \eqref{eq:depth-trace-comparison} for $f$, $g_0$, and $g_1$, we obtain
\begin{align*}
 \|f\|_{\dot W^{2,p}(E)}^p
 &\lesssim \sum_{\nu=1}^k|\ell_\nu(f)|^p
 \lesssim N^{1-p}\sum_{\nu=1}^k\left[|\ell_\nu(g_0)|^p+|\ell_\nu(g_1)|^p\right]\\
 &\lesssim N^{1-p}\left[\|g_0\|_{\dot W^{2,p}(E)}^p
                       +\|g_1\|_{\dot W^{2,p}(E)}^p\right]
 \lesssim N^{1-p},
\end{align*}
where the last inequality used \eqref{eq:subset-test-upper}.
This contradicts \eqref{eq:subset-test-lower} for sufficiently large $N$.
This completes the proof of Proposition~\ref{prop:trace-depth-sharp}.
\end{proof}

\begin{proposition}\label{prop:two-exponents}
Let $p\in(1,2)$ and $q\in(p,2)$. For any $M_p,M_q\in(0,\infty)$, there
exist a finite set $E\subset\mathbb R^2$ contained in the union of two parallel
lines and a function $f:E\to\mathbb R$ such that no
$F\in\dot W^{2,p}(\mathbb R^2)\cap\dot W^{2,q}(\mathbb R^2)$ with $F|_E=f$ satisfies
$\|D^2F\|_{L^r(\mathbb R^2)}\leq M_r\|f\|_{\dot W^{2,r}(E)}$ for both $r=p$
and $r=q$.
\end{proposition}

\begin{proof}
Fix $\gamma\in(\frac{1}{2-p},\frac{1}{2-q})$. By the choice of $\gamma$,
$N^{-\gamma}\in(0,\frac{1}{N})$ for any integer $N\geq2$ and, as $N\to\infty$,
\begin{equation}\label{eq:two-scales}
  N^{1-\gamma(2-p)}\to0\ \text{and}\ N^{1-\gamma(2-q)}\to\infty.
\end{equation}
For any integer $N\geq2$, let $X_N$ be as in \eqref{eq:depth-parameters} and
$E:=[X_N\cup(2+X_N)]\times\{0,N^{-\gamma}\}.$
For any $(x,y)\in E$, define $f(x,y):=y\mathbf 1_{X_N}(x)$. By
\eqref{eq:separated-point-bound} with radius $N^{-\gamma}$ and
\eqref{eq:trace-norm} with the extension $(x,y)\mapsto y\chi(x,y)$, we
obtain, respectively,
\begin{equation}\label{eq:two-traces}
 \|f\|_{\dot W^{2,p}(E)}^p\lesssim N^{1-\gamma(2-p)}
 \ \text{and}\ \|f\|_{\dot W^{2,q}(E)}\lesssim 1 ,
\end{equation}
where $\chi$ is as in the proof of \eqref{eq:subset-test-upper} and the
implicit positive constants are independent of $N$.
Suppose that for any integer $N\geq2$ there exists an extension
$F_N\in\dot W^{2,p}(\mathbb R^2)\cap\dot W^{2,q}(\mathbb R^2)$ of $f$ satisfying
both bounds in Proposition~\ref{prop:two-exponents}. From
\eqref{eq:two-scales} and \eqref{eq:two-traces}, we deduce that, as
$N\to\infty$,
\begin{equation}\label{eq:two-norms}
  \|D^2F_N\|_{L^p(\mathbb R^2)}\to0,\quad
  \sup_{N\geq2}\|D^2F_N\|_{L^q(\mathbb R^2)}<\infty .
\end{equation}
Since $F_N|_E=f$, it follows that
$F_N(a,N^{-\gamma})-F_N(a,0)=N^{-\gamma}\mathbf 1_{X_N}(a)$ for any
$a\in X_N\cup(2+X_N)$. Applying \eqref{eq:depth-row} to $F_N$ and
$F_N(\cdot+(2,0))$ with $r=q$ and $\delta=N^{-\gamma}$, and using
\eqref{eq:strip-difference} for $u=\partial_2F_N$, we obtain
\begin{align*}
 1
 &\leq |1-(\partial_2F_N)_{S_N}|+|(\partial_2F_N)_{S_N+(2,0)}|
     +|(\partial_2F_N)_{S_N}-(\partial_2F_N)_{S_N+(2,0)}|\\
 &\lesssim N^{-\frac{1-\gamma(2-q)}{q}}\|D^2F_N\|_{L^q(\mathbb R^2)}
       +\|D^2F_N\|_{L^p(\mathbb R^2)}
 \to0,
\end{align*}
where $S_N$ is as in Lemma~\ref{lem:strip-estimates}, the implicit positive
constant is independent of $N$, the second inequality also used H\"older's
inequality on $(0,3)\times(0,1)$, and the limit used
\eqref{eq:two-scales} and \eqref{eq:two-norms}.
This completes the proof of Proposition~\ref{prop:two-exponents}.
\end{proof}

\subsection{Passage from Finite to Infinite Sets}
\label{sec:infinite-sets}

In this subsection, we prove Theorem~\ref{thm:main} for infinite sets by
adapting the Banach limit argument of Fefferman, Israel, and Luli
\cite[Section~19]{FIL}.

\begin{proof}[Proof of Theorem~\ref{thm:main} for infinite sets]
Fix $p\in(1,2)$, an infinite set $E\subset\mathbb R^2$, and two distinct points
$a_1,a_2\in E$. If $E$ is contained in the line through $a_1$ and $a_2$,
then we fix $a_3\in\mathbb R^2$ outside that line. Otherwise, we fix $a_3\in E$
outside that line. Let $(E_N)_{N\geq1}$ be an increasing sequence of
finite subsets of $E$ whose union is dense in $E$ and such that
$E\cap\{a_1,a_2,a_3\}\subset E_1$.

Fix $f\in\dot W^{2,p}(E)$ and define $F_N:=T_{E_N,p}(f|_{E_N})$ for any
positive integer $N$, where $T_{E_N,p}$ is the operator constructed in
Subsection~\ref{sec:extension-proof}. Using \eqref{eq:main} for $E_N$
and \eqref{eq:trace-norm}, we obtain
\begin{equation}\label{eq:infinite-finite-bound}
  F_N|_{E_N}=f|_{E_N}\ \text{and}\
  \|D^2F_N\|_{L^p(\mathbb R^2)}
  \leq C_p\|f|_{E_N}\|_{\dot W^{2,p}(E_N)}
  \leq C_p\|f\|_{\dot W^{2,p}(E)}.
\end{equation}
If $a_3\notin E$, then we replace $F_N$ by $F_N-F_N(a_3)L$, where $L$
is the affine function that vanishes on the line through $a_1$ and $a_2$
and satisfies $L(a_3)=1$. This replacement makes $F_N(a_3)=0$ and
preserves \eqref{eq:infinite-finite-bound} because $L|_E=0$ and $D^2L=0$.
In both cases, $F_N$ depends linearly on $f$, and $F_N(a_i)$ is
independent of $N$ for any $i\in\{1,2,3\}$.

For any open square $Q$ containing $a_1,a_2,a_3$, define the affine
polynomial $P_N(x):=F_N(a_1)+(\nabla F_N)_Q\cdot(x-a_1)$. Using
\eqref{eq:square-affine-remainder} with $x=a_1$ and the Poincar\'e
inequality for $\nabla F_N$ on $Q$, we obtain
\[
  \|F_N-P_N\|_{W^{2,p}(Q)}+\|F_N-P_N\|_{C(\overline Q)}
  \lesssim\|D^2F_N\|_{L^p(Q)}.
\]
Using this and the equivalence of norms on the finite-dimensional
space, we obtain
\begin{align}
  \|F_N\|_{W^{2,p}(Q)}
  &\lesssim\|D^2F_N\|_{L^p(Q)}+\sum_{i=1}^3|P_N(a_i)|\notag\\
  &\lesssim\|D^2F_N\|_{L^p(Q)}+\sum_{i=1}^3|F_N(a_i)|,\label{eq:infinite-local-bound}
\end{align}
where the implicit positive constants are independent of $N$.

Let $\operatorname{BLim}:\ell^\infty\to\mathbb R$ be a fixed \emph{Banach limit},
that is, a linear functional satisfying
\begin{equation}\label{eq:banach-limit-bound}
  |\operatorname{BLim}_{N\to\infty}t_N|\leq\limsup_{N\to\infty}|t_N|
\end{equation}
for any bounded real sequence $(t_N)_{N\geq1}$ and
\[
  \operatorname{BLim}_{N\to\infty}t_N=\lim_{N\to\infty}t_N
\]
whenever $(t_N)_{N\geq1}$ converges, where
$\operatorname{BLim}_{N\to\infty}t_N:=\operatorname{BLim}((t_N)_{N\geq1})$.
The existence of such a functional follows from the Hahn--Banach theorem
(see \cite[p.\,138]{FIL}). By \eqref{eq:infinite-finite-bound},
\eqref{eq:infinite-local-bound}, and the embedding
$W^{2,p}(Q)\hookrightarrow C(\overline Q)$, we find that
$(F_N(x))_{N\geq1}$ is bounded for any $x\in\mathbb R^2$. Thus, we define
\[
  (T_{E,p}f)(x):=\operatorname{BLim}_{N\to\infty}F_N(x).
\]
By the linearity of $F_N$ in $f$ and of $\operatorname{BLim}$, we find
that $T_{E,p}$ is linear.

For a normed space $X$, we denote its dual space by $X^*$.
For any such $Q$, the bound in \eqref{eq:infinite-local-bound} gives a
bounded linear functional on $[W^{2,p}(Q)]^*$ by taking the Banach limit
of $\Lambda(F_N|_Q)$ for any $\Lambda\in[W^{2,p}(Q)]^*$.
By the reflexivity of $W^{2,p}(Q)$, there exists
$G_Q\in W^{2,p}(Q)$ such that, for any $\Lambda\in[W^{2,p}(Q)]^*$,
\begin{equation}\label{eq:infinite-local-limit}
  \Lambda(G_Q)=\operatorname{BLim}_{N\to\infty}\Lambda(F_N|_Q).
\end{equation}
Using \eqref{eq:infinite-local-limit} with $\Lambda(G):=G(x)$ for
$x\in Q$, we find that the continuous representative of $G_Q$ equals
$T_{E,p}f$ on $Q$. Here the boundedness of $\Lambda$ follows from the
embedding $W^{2,p}(Q)\hookrightarrow C(\overline Q)$.

For any $\Phi\in L^{p'}(Q;\mathbb R^{2\times2})$ with $p':=\frac{p}{p-1}$,
using \eqref{eq:infinite-local-limit} with
$\Lambda(G):=\int_Q D^2G\cdot\Phi\,d x$, we obtain
\[
  \left|\int_Q D^2(T_{E,p}f)\cdot\Phi\,d x\right|
  \leq \sup_{N\geq1}\|D^2F_N\|_{L^p(Q)}\|\Phi\|_{L^{p'}(Q)}
  \leq C_p\|f\|_{\dot W^{2,p}(E)}\|\Phi\|_{L^{p'}(Q)},
\]
where the first inequality used \eqref{eq:banach-limit-bound} and
H\"older's inequality, and the second used \eqref{eq:infinite-finite-bound}.
By the monotone convergence theorem, we obtain
$\|D^2T_{E,p}f\|_{L^p(\mathbb R^2)}\leq C_p\|f\|_{\dot W^{2,p}(E)}$.
For any $x\in\bigcup_{N\geq1}E_N$, since $F_N(x)=f(x)$ for $N$
sufficiently large, it follows that $(T_{E,p}f)(x)=f(x)$.
By density and the continuity of $T_{E,p}f$ and $f$ on $E$, we conclude
that $(T_{E,p}f)|_E=f$. This completes the proof of
Theorem~\ref{thm:main}.
\end{proof}

\noindent\textbf{Acknowledgements.}
The main mathematical ideas in this 
article originated from
the authors, begined with the Whitney
extension problems in critical Besov and 
Triebel--Lizorkin spaces. 
The authors used 
generative AI tools to 
develop part of mathematical arguments 
in this article. 
The authors checked the 
arguments proposed by the models, 
refined the proof strategies, 
and developed further mathematical 
ideas through these discussions. 
The authors take full responsibility 
for the content of the article.

\bigskip
\noindent\begin{minipage}{\linewidth}
\noindent Dachun Yang, Wen Yuan and Yirui Zhao
\medskip

\noindent Laboratory of Mathematics and Complex Systems
(Ministry of Education of China), School of Mathematical Sciences,
Institute for Advanced Study, Beijing Normal University,
Beijing 100875, The People's Republic of China
\smallskip

\noindent\textit{E-mails:} \texttt{dcyang@bnu.edu.cn} (D. Yang)

\noindent\phantom{\textit{E-mails:}} \texttt{wenyuan@bnu.edu.cn} (W. Yuan)

\noindent\phantom{\textit{E-mails:}} \texttt{yiruizhao@mail.bnu.edu.cn} (Y. Zhao)
\end{minipage}

\end{document}